\newcommand{\Tt}{\enm{\cal{T}}}
\newcommand{\Uu}{\enm{\cal{U}}}
\newcommand{\Vv}{\enm{\cal{V}}}
\newcommand{\Ww}{\enm{\cal{W}}}

\renewcommand{\phi}{\varphi}
\renewcommand{\theta}{\vartheta}
\documentclass[12pt,oneside,reqno]{amsart}
 
\usepackage[all]{xy}                        %
\usepackage[hyperindex=true, colorlinks=true, linkcolor=blue, filecolor=black,
citecolor=blue, urlcolor=blue, bookmarks=true, pagebackref=true,
pdftitle={Extension-weight covering quivers and toric wildness of rational normal scrolls}]{hyperref}

\usepackage[margin=1in]{geometry}
\usepackage[table]{xcolor}
\usepackage{colortbl, array, booktabs}

\definecolor{lightred}{rgb}{1, 0.85, 0.85}
\definecolor{lightblue}{rgb}{0.85, 0.9, 1}
\definecolor{darkline}{rgb}{0.4, 0.4, 0.4} 
\usepackage{verbatim}
\usepackage[numbers]{natbib}
\CompileMatrices                            

\UseTips                                    

\usepackage[bookmarks=true]{hyperref}       
\hypersetup{
    colorlinks=true,    
    linkcolor=blue,     
    citecolor=blue,     
    filecolor=blue,     
    urlcolor=blue       
}
\usepackage{amssymb,latexsym,amsmath,amscd}
\numberwithin{equation}{section}
\usepackage{xspace}
\usepackage{color}
\usepackage{graphicx}
\usepackage{caption}
\usepackage{mathtools}
\usepackage{tikz}
\usetikzlibrary{cd}
\usepackage[utf8]{inputenc}
\usepackage{fourier}
\usepackage{array}
\usepackage{makecell}
\usepackage{colortbl}
\usepackage{bm}
\usepackage{array}
\usepackage{subcaption}
\usepackage[table]{xcolor}
\usepackage{multirow}
\usetikzlibrary{arrows.meta,positioning,calc}

\definecolor{lightred}{RGB}{255,220,220}
\definecolor{lightblue}{RGB}{220,235,255}

\newcolumntype{L}[1]{>{\raggedright\let\newline\\\arraybackslash\hspace{0pt}}m{#1}}
\newcolumntype{C}[1]{>{\centering\let\newline\\\arraybackslash\hspace{0pt}}m{#1}}
\newcolumntype{R}[1]{>{\raggedleft\let\newline\\\arraybackslash\hspace{0pt}}m{#1}}
\definecolor{lightred}{rgb}{1.0,0.9,0.9}
\definecolor{lightblue}{rgb}{0.9,0.9,1.0}

\reversemarginpar

\theoremstyle{plain}
\newtheorem{theorem}{Theorem}[section]
\newtheorem*{theorem*}{Theorem}
\newtheorem{proposition}[theorem]{Proposition}
\newtheorem{corollary}[theorem]{Corollary}
\newtheorem{lemma}[theorem]{Lemma}

\newtheorem{claim}{Claim}[theorem]

\newenvironment{claimproof}[1][Proof of claim]{\begin{proof}[#1]}{\end{proof}}

\theoremstyle{definition}
\newtheorem{definition}[theorem]{Definition}

\newtheorem{remark}[theorem]{Remark}

\newcommand{\enm}[1]{\ensuremath{#1}}          %
\newcommand{\op}[1]{\operatorname{#1}}
\newcommand{\cal}[1]{\mathcal{#1}}

\renewcommand{\bar}[1]{\overline{#1}}

\newcommand{\CC}{\enm{\mathbb{C}}}

\newcommand{\RR}{\enm{\mathbb{R}}}

\newcommand{\ZZ}{\enm{\mathbb{Z}}}
\newcommand{\FF}{\enm{\mathbb{F}}}

\renewcommand{\AA}{\enm{\mathbb{A}}}
\newcommand{\PP}{\enm{\mathbb{P}}}

\newcommand{\Aa}{\enm{\cal{A}}}
\newcommand{\Bb}{\enm{\cal{B}}}

\newcommand{\Ee}{\enm{\cal{E}}}
\newcommand{\Ff}{\enm{\cal{F}}}
\newcommand{\Gg}{\enm{\cal{G}}}

\newcommand{\Kk}{\enm{\cal{K}}}
\newcommand{\Ll}{\enm{\cal{L}}}
\newcommand{\Mm}{\enm{\cal{M}}}
\newcommand{\Nn}{\enm{\cal{N}}}
\newcommand{\Oo}{\enm{\cal{O}}}
\renewcommand{\epsilon}{\varepsilon}

\newcommand{\Pic}{\op{Pic}}

\newcommand{\Hom}{\op{Hom}}

\newcommand{\Ext}{\op{Ext}}

\newcommand{\End}{\op{End}}

\newcommand{\Filt}{\mathbf{Filt}}

\renewcommand{\to}[1][]{\xrightarrow{\ #1\ }}

\newcommand{\old}[1]{}

\makeatletter
\NewCommandCopy\@@pmod\pmod
\DeclareRobustCommand{\pmod}{\@ifstar\@pmods\@@pmod}
\def\@pmods#1{\mkern4mu({\operator@font mod}\mkern 6mu#1)}
\makeatother

\newcommand{\Rep}{\mathbf{Rep}}
\newcommand{\Ulr}{\mathbf{Ulr}}

\newcommand{\aCM}{\mathbf{aCM}}

\begin{document}
\renewcommand{\arraystretch}{1.4}
\arrayrulecolor{darkline}

\title[Extension-weight covering quivers and toric wildness of rational normal scrolls]{Extension-weight covering quivers \\and toric wildness of rational normal scrolls}

\author{Yeonjae Hong and Sukmoon Huh}

\address{Gyeongsang National University, Jinju 52828, Korea}
\email{hnjae529@gmail.com}

\address{Sungkyunkwan University, Suwon 440-746, Korea}
\email{sukmoonh@skku.edu}

\thanks{YH was supported by the Global--Learning \& Academic research institution for Master's$\cdot$PhD students, and Postdocs (LAMP) Program of the National Research Foundation of Korea (NRF), funded by the Ministry of Education (No.~RS-2023-00301974). SH was supported by the National Research Foundation of Korea (NRF) grant funded by the Korean government (MSIT) (No.~RS-2023-00208874).}



\begin{abstract}
We determine the toric representation type of polarized smooth rational normal scrolls. Our principal tool is an extension-weight covering quiver associated with an orthogonal pair of toric aCM bundles. Suitable finite connected subquivers produce wild hereditary subcategories and Schur families of unbounded dimension. Syzygy bundle, Koszul--Steiner, and equivariant blow-up constructions are used to treat the boundary polarizations. Apart from the finite surface cases arising from minimal scrolls and the three explicitly described toric-countable polarizations, every ample polarization is toric-wild.
\end{abstract}

\maketitle
\tableofcontents

\section{Introduction}
Arithmetically Cohen–Macaulay vector bundles provide a natural meeting point of algebraic geometry and representation theory. Given a polarized projective variety $(X,H)$, a vector bundle $\Ee$ is called arithmetically Cohen–Macaulay, or aCM, if
\[
\mathrm{H}^i\bigl(X,\mathcal \Ee(tH)\bigr)=0 \qquad\text{for every }t\in\ZZ\text{ and }0<i<\dim X.
\]
The problem of classifying indecomposable aCM bundles leads naturally to the trichotomy of finite, tame, and wild representation type; see \cite{EH88, CMP12, FM17, DJ21}. Roughly speaking, varieties of finite type admit only finitely many indecomposable aCM bundles up to twist, those of tame type admit controlled one-parameter families, whereas in the wild case the classification problem contains the representation theory of the free algebra in two variables. Even on a fixed variety, this representation type can change substantially with the polarization.

Suppose now that $X$ is toric, with dense torus $T$. Restricting to $T$-equivariant aCM bundles gives a finer representation problem. A toric vector bundle is described by Klyachko filtrations, but not every ordinary family of aCM bundles admits compatible equivariant structures; see \cite{Kly91, Per03}. Thus ordinary aCM representation type does not by itself determine toric aCM representation type. A typical example occurs for the quartic scroll: its ordinary aCM category is tame, whereas the one-parameter regular Kronecker families contain only two gradable members in each size; see \cite{FM17}. This motivates a toric-countable class between toric-finite type and strictly toric-tame behavior. Recent work by the authors determines the toric representation type of the Veronese surface in \cite{HH-Veronese}.

In this paper we consider smooth rational normal scrolls $S=\PP (\Ee_0)$ with
\[
\Ee_0\cong \bigoplus_{i=0}^{n}\Oo_{\PP^1}(\delta_i), \qquad 0=\delta_0\leq\cdots\leq\delta_n,
\]
and use the normalized basis $H_0,F$ of $\Pic(S)$, with respect to which
\[
\Ll\cong \Oo_S(a,d):=\Oo_S(aH_0+dF)
\]
is ample precisely when $a,d\geq1$. The surface case is the specialization $n=1$: if $m=\delta_1$, we write $S=\FF_m$, $H_0=C+mF$, and
\begin{equation}\label{intro-change-coordinates}
\Oo_S(a,d)=\Oo_{\FF_m}\bigl(aC+(am+d)F\bigr)=\Oo_{\FF_m}(a,b)
\end{equation}
with $b:=am+d$. 

The main strategy is to translate the classification of toric aCM bundles into a problem in quiver representation theory. Klyachko's description of toric vector bundles by compatible filtrations \cite{Kly91} allows equivariant extension spaces to be decomposed into character spaces. Given two suitable toric aCM bundles, these character spaces determine an infinite bipartite covering quiver. Representations supported on finite subquivers give rise to exact fully faithful extension functors into the category of toric aCM bundles. The representation type of the resulting quivers can then be detected by their Tits forms, Schur roots, and spaces of representations \cite{Kac,Scho}. In particular, finite patches with sufficiently large first Betti number yield wild hereditary subcategories, while their thin Schur representations give families of arbitrarily large dimension. For brevity, we refer to finite connected subquivers of the covering quiver as finite patches. This combines the filtration-theoretic description of toric bundles with the quiver-theoretic approach to Cohen--Macaulay representation type; see also \cite{DJ21}.

Our main result is the following classification.

\begin{theorem}\label{intro-main}
The rational normal scroll $S=\PP \bigl(\bigoplus_{i=0}^{n}\Oo_{\PP^1}(\delta_i)\bigr)$ is toric-wild for every polarization, except for
\begin{itemize}
\item [(i)] $\bigl(S(0,0), \Oo_S(1,1) \bigr):$ toric-finite;\smallskip
\item [(ii)] $\bigl(S(0,0), \Oo_S(a,b) \bigr)$ with $(a,b)\in \{(1,2), (2,1)\}: $ toric-countable;\smallskip
\item [(iii)] $\bigl(S(0,1), \Oo_S(1,1) \bigr): $ toric-finite;\smallskip
\item [(iv)] $\bigl(S(0,2), \Oo_S(1,1) \bigr): $ toric-countable. 
\end{itemize}
\end{theorem}

\noindent We establish in Section~3 the extension-weight covering theorem for an arbitrary simple orthogonal pair of toric aCM bundles. It proves, once and for all, that finite-support representations give an exact fully faithful functor into the equivariant aCM category and that first extension groups inject under this functor.

We first apply this construction to the smooth quadric $Q=\FF_0$ in Section \ref{quadratic}. For the polarization $\Oo_Q(H)\cong\Oo_Q(a,b)$, we consider the two aCM line bundles 
\[
\Aa=\Oo_Q(a-1,-1), \qquad \Bb=\Oo_Q(-1,b-1).
\]
Their extension space has dimension $\dim \Ext^1_Q(\Bb,\Aa)=(a+1)(b-1)$, and its torus-weight decomposition is multiplicity-free, with weights forming a rectangular lattice configuration. This gives rise to a bipartite extension-weight covering quiver in Definition~\ref{general-covering-quiver}: its vertices are character shifts of $\Aa$ and $\Bb$, while its arrows correspond precisely to the homogeneous components of 
\[
\Ext_Q^1(\Bb,\Aa)=\bigoplus_{i=0}^{a}\bigoplus_{j=0}^{b-2}\CC_{\mu_{i\!j}}.
\]
Representations with finite support determine equivariant extensions, and the resulting functor from suitable finite subquivers to toric aCM bundles is exact and fully faithful; see Theorem~\ref{general-covering}. This construction allows us to transfer representation-theoretic complexity directly to the geometry. When $a,b\ge 2$, the covering quiver contains finite subquivers admitting Schur representations $R$ with $\dim_{\CC} \Ext^1(R,R)\geq3$. Using universal self-extensions, we obtain an exact representation embedding of modules over the free algebra $\CC\langle x,y\rangle$ in Theorem \ref{toric-wild-Q}, proving the toric-wildness for $\bigl(Q,\Oo_Q(a,b)\bigr)$ with $a,b\geq2$.

The boundary case behaves quite differently. For the polarization $\Oo_Q(1,2)$, and symmetrically for $\Oo_Q(2,1)$ as the polarization, the relevant extension space is two-dimensional and the ordinary aCM classification is governed by the two-arrow Kronecker quiver. Its regular representations form the familiar one-parameter families $\mathrm{R}_n(\lambda)$ with $\lambda\in\mathbb P^1$. Equivariance, however, imposes a grading compatible with the two distinct torus weights. Among the regular representations only the representations corresponding to the two torus-fixed parameters, namely $\mathrm{R}_n(0)$ and $\mathrm{R}_n(\infty)$, admit such a grading. Thus the one-dimensional ordinary families collapse to finitely many toric objects in each rank; see Proposition \ref{pol-(1,2)}. This provides a particularly transparent example of the difference between ordinary and equivariant representation type.

We then extend the covering-quiver method to arbitrary Hirzebruch surfaces. For a polarization $\Oo_{\FF_m}(a,b)$ with $d=b-am$, we introduce two toric $(a,b)$-aCM line bundles $\Aa_m$ and $\Bb_m$ satisfying the required orthogonality properties and
\[
\dim_\CC \Ext_{\FF_m}^1(\Bb_m,\Aa_m) =2d+m-2.
\]
The homogeneous components of this extension group again define an extension-weight covering quiver. Once at least three distinct weights occur, we construct finite connected subquivers with arbitrarily large first Betti number in Proposition \ref{existence-finite-quiver}. Their all-one dimension vectors are Schur and have negative Tits form, yielding wild hereditary subquivers. As a consequence, we obtain the toric-wildness of $\bigl(\FF_m,\Oo_{\FF_m}(a,b)\bigr)$ with $m+2d\geq5$ in Theorem \ref{H-wild}. The remaining cases require additional arguments. The rational normal scroll
$\bigl(\FF_1,\Oo_{\FF_1}(1,2)\bigr)$ is toric-finite, while $\bigl(\FF_2,\Oo_{\FF_2}(1,3)\bigr)$ is toric-countable; see Proposition \ref{T-tame-finite}. 

To treat further polarizations not detected by the initial pair of line bundles, we develop a second construction based on toric exceptional pairs and Kronecker representations in Section \ref{another}, so called the {\it Koszul-Steiner} construction. By overlapping two homogeneous Kronecker stars we construct high-rank Schur toric aCM bundles with large self-extension spaces in Proposition \ref{Fm-KS-seed}. This construction provides another source of toric wildness and proves, in particular, that $\bigl(\FF_m,\Oo_{\FF_m}(a,b)\bigr)$ is toric-wild whenever $m\geq1$ and $a\geq4$; see Theorem \ref{Fm-KS-wild}. 

We next relate the remaining cases on $\FF_1$ to toric Ulrich bundles on the Veronese surface in Theorem \ref{blow-up}. Pullback under the toric blow-up
\[
\pi:\FF_1\longrightarrow\PP^2,
\]
followed by a suitable line-bundle twist, defines a fully faithful equivariant functor carrying Ulrich bundles on $\bigl(\PP^2,\Oo_{\PP^2}(a+1)\bigr)$ to Ulrich bundles on $\bigl(\FF_1,\Oo_{\FF_1}(a,a+1)\bigr)$. Hence toric Ulrich-wildness of the corresponding Veronese surface implies toric Ulrich-wildness of the Hirzebruch surface. Together with explicit syzygy bundle constructions on $\FF_2$ in Proposition \ref{F2-a=2,3}, this settles several of the low-degree cases not covered by the general covering-quiver criterion.

Finally, in Proposition \ref{main-criterion} of Section \ref{higher}, we show that all rational normal scrolls of dimension at least three are toric-wild for every ample polarization, using the same strategy in the preceding sections with a new pair of mutually orthogonal line bundles $(\Aa_{\mathrm u}, \Bb_{\mathrm u})$ from Lemma~\ref{AB-acm} and Proposition~\ref{uniform-orth-ext}. 

The main theme throughout the paper is that the representation type of toric aCM bundles is encoded not merely by the dimension of an extension space, but by the configuration of its torus weights. Passing from an equivariant extension problem to its extension-weight covering quiver makes this principle explicit: sparse one-dimensional weight configurations may force discrete behavior, whereas sufficiently rich configurations contain finite wild subquivers. In this way, the combinatorics of the character lattice provides a direct bridge between toric geometry and the representation theory of quivers.

We conclude with an outline of the paper. Section~2 reviews toric vector bundles, Klyachko filtrations, equivariant aCM bundles, and toric representation type. Section~3 proves the general extension-weight covering theorem and its wildness criterion. Section~\ref{quadratic} treats the smooth quadric surface. Section~\ref{Hirzebruch} applies the general construction to Hirzebruch surfaces, while Section~\ref{another} develops the Koszul--Steiner, blow-up, and syzygy constructions needed for the remaining boundary polarizations. Section~\ref{higher} treats all higher-dimensional scrolls.

The authors used ChatGPT 6 Pro as an auxiliary tool in this work. The authors verified and completed all mathematical arguments and take full responsibility for the content of this paper.


\section{Preliminaries}
An $n$-dimensional \textit{toric variety} is an irreducible variety $X$ containing a torus $T \cong \left(\CC^{\times}\right)^{n}$ as a Zariski open subset such that the action of $T$ on itself extends to an algebraic action of $T$ on $X$. Given $m = (a_{1}, \dots , a_{n}) \in \mathbb{Z}^n$, the character $\chi^{m}: (\mathbb{C}^{\times})^{n}\rightarrow \mathbb{C}^{\times}$ is defined by 
\[
\chi^{m}(t_{1},\dots,t_{n}) = {t_{1}}^{a_1} \dots {t_{n}}^{a_{n}}.
\]
The set of characters forms a free abelian group $M$ of rank $n$. A \textit{one-parameter subgroup} of $T$ is a morphism $\ u: \mathbb{C}^{\times} \rightarrow T$ that is a group homomorphism. The one-parameter subgroups form a free abelian group $N$ of rank $n$. We define $N_{\mathbb{R}} := N \otimes_{\mathbb{Z}} \mathbb{R}$ and $M_{\mathbb{R}} := M \otimes_{\mathbb{Z}} \mathbb{R}$. There is a natural pairing \( \langle \cdot, \cdot \rangle \colon M \times N \to \mathbb{Z} \), defined by the relation
\[
m \circ u(t) = t^{\langle m, u \rangle},
\]
for all \( t \in \mathbb{C}^\times \), where \( m \in M \) and \( u \in N \). Given a fan $\Sigma$ in $N_{\mathbb{R}}$, each cone $\sigma\in \Sigma$ produces an affine toric variety $U_{\sigma}= \operatorname{Spec}(\mathbb{C}[S_{\sigma}])$ for the semigroup $S_{\sigma}=\sigma^\vee \cap M$, gluing together to form a toric variety $X$ with $U_\sigma$ as a \( T \)-invariant affine chart of $X$; see \cite{Ful93} and \cite[Chapter 3]{CLS11}. There exists a one-to-one correspondence between the set of rays $\rho \in \Sigma(1)$ and the set of $T$-invariant prime Weil divisors $D_\rho$. For the remainder of this section, we assume that $X=X_\Sigma$ is smooth and complete. 

Given a cone \( \sigma \), one can define a preorder $\preceq_{\sigma}$ on \( M \) via
\[
m \preceq_{\sigma} m' \quad \text{if and only if} \quad m' - m \in S_{\sigma}.
\]
This allows us to define filtrations and associated vector spaces.

\begin{definition}
A \textit{\(\sigma\)-family} $\hat{E}^{\sigma}$ consists of a collection of vector spaces $\left\{E^\sigma_{ m} \right\}_{m \in M}$ equipped with transition maps
\[
\chi^\sigma_{m, m'}: E^\sigma_{m} \to E^\sigma_{m'}
\]
for each \( m \preceq_{\sigma} m' \), subject to the following conditions:
\begin{enumerate}
    \item \( \chi^\sigma_{m, m} \) is the identity map.
    \item If \( m \preceq_{\sigma} m' \preceq_{\sigma} m'' \), then \( \chi^\sigma_{m, m''} = \chi^\sigma_{m', m''} \circ \chi^\sigma_{m, m'} \).
\end{enumerate}
\end{definition}

\noindent Every $T$-equivariant quasi-coherent sheaf over $ U_{\sigma}$ gives rise to a corresponding $\sigma$-family through its isotypical decomposition. Specifically, one sets
\[
E^\sigma_{ m} = \Gamma(U_{\sigma}, \mathcal{E})_m,
\]
where the right-hand side denotes the \( m \)-th isotypical component. The transition maps are given by multiplication with monomials in the coordinate ring $\mathbb{C}[S_{\sigma}]$. According to \cite[Theorem 4.5]{Per03}, the category of $T$-equivariant quasi-coherent sheaves over $U_{\sigma}$ is equivalent to the category of $\sigma$-families. To describe a $T$-equivariant quasi-coherent sheaf in terms of filtrations on an abstract toric variety, we consider the following definition, which corresponds to the gluing of $\sigma$-families. 
\begin{definition}\cite[Definition 4.8]{Per03} A collection $\left\{ \hat{E}^{\sigma} \right\}_{\sigma \in \Sigma}$ of $\sigma$-families is called a $\Sigma$-\textit{family} if for each pair $\tau \prec \sigma$ with inclusions $i_{\sigma}^{\tau} : U_{\tau} \hookrightarrow U_{\sigma}$ there exists an isomorphism of families $\eta_{\tau\sigma} : i_{\sigma}^{\tau*} \hat{E}^{\sigma} \cong \hat{E}^{\tau}$ such that for each triple $\rho \prec \tau \prec \sigma$, the following equality holds: $\eta_{\rho\sigma} = \eta_{\rho\tau} \circ {i_{\tau }^{\rho}}^* \eta_{\tau\sigma}$.
\end{definition}

If the sheaf $\Ee$ is torsion-free, all vector spaces within the \(\Sigma\)-family can be regarded as subspaces of the fiber of $\Ee$ at the identity point of the torus. Throughout the paper, we denote the fiber of a sheaf $\Ee$ at the identity point by $E$, using roman font to distinguish it from the sheaf itself. This convention also applies to other sheaves such as $\Ff$, $\Gg$, etc. Moreover, if the sheaf is reflexive, the $\Sigma$-families for $\sigma \in \Sigma(1)$ determine the rest; see \cite[Theorem 4.21]{Per03}.

Denote the set of rays by $\{\rho_0, \dots, \rho_q\}$, and let $u_i$ denote the primitive vector of $\rho_i$. For a fixed vector space $E$, we consider a collection of decreasing $\ZZ$-filtrations $\{E^{\rho_i}(\bullet) \}_{{\rho_i} \in \Sigma(1)}$ with 
\[
E^{\rho_i}(\bullet): \quad E\supseteq \dots \supseteq E^{\rho_i}(-1) \supseteq E^{\rho_i}(0) \supseteq E^{\rho_i} (1) \dots \supseteq 0
\]
for each ray $\rho_i\in \Sigma(1)$. The filtrations $\{E^{\rho_i}(\bullet)\}_{\rho_i\in\Sigma(1)}$ are said to be {\it full} if, for each $\rho_i\in\Sigma(1)$, $E^{\rho_i}(j)=E$ for $j\ll0$ and $E^{\rho_i}(j)=0$ for $j\gg0$. Unless otherwise specified, all filtrations are assumed to be full. Then Klyachko presented a theorem to express $T$-equivariant reflexive sheaves as a set of decreasing $\ZZ$-filtrations.

\begin{theorem}\textnormal{\cite[Theorem 1.3.2]{Kly91}}\label{kly} The category of $T$-equivariant reflexive sheaves on $X$ is equivalent to the category of decreasing $\mathbb{Z}$-filtrations $\{E^{\rho_i} (\bullet)\}_{{\rho_i} \in \Sigma(1)}$. Such a reflexive sheaf is a toric bundle if and only if the corresponding filtrations satisfy the following compatibility condition:

\leftskip=2em 
\noindent $\mathrm{(C)}$ For any cone $\sigma \in \Sigma$, the filtrations $\{E^{\rho_i} (\bullet)\}_{{\rho_i} \in \sigma(1)}$ consist of coordinate subspaces of some basis of $E$. 
\rightskip=3em
\end{theorem}

\noindent Let $X$ be a smooth toric variety with a polarization $H$. 
\begin{definition}
A $T$-equivariant vector bundle $\Ee$ on $X$ is called \emph{arithmetically Cohen--Macaulay} with respect to $H$, or simply \emph{$H$-aCM}, if
\[
\mathrm{H}^i\bigl(X,\Ee \otimes \Oo_X(tH)\bigr)=0
\qquad
\text{for every $t\in\mathbb Z$ and $0<i<n$.}
\]
The exact category of $T$-equivariant $H$-aCM vector bundles is denoted by $\aCM_T(X,H)$.
\end{definition}

For a character $\chi\in M$, let $\CC_\chi$ denote the trivial line bundle endowed with the $T$-linearization determined by $\chi$. For a coherent sheaf $\Ff$ on $X$, we write $\Ff_{\chi}:=\Ff\otimes \CC_{\chi}$. 

\begin{definition}
For $\Ee,\Ff\in\aCM_T(X,H)$, write $\Ee\sim_{H}\Ff$ if there exist $q\in\mathbb \ZZ$ and $\chi\in M$ such that
\[
\Ff\cong_T \Ee\otimes \Oo_X(qH)\otimes\CC_\chi.
\]
Thus we identify both the usual degree shifts and changes of equivariant structure by a character of the torus. Note that the quotient by character twists is essential; without it, a single underlying bundle generally gives infinitely many equivariant bundles by changing its linearization.
\end{definition}

\begin{definition}
Let $Z$ be a variety on which $T$ acts trivially. An \emph{algebraic family} of toric $H$-aCM bundles parametrized by $Z$ is a $T$-equivariant vector bundle $\Ee$ on $X\times Z$ such that
\[
\Ee_z:=\Ee_{|{X\times\{z\}}}
\]
is $H$-aCM for every $z\in Z$. The family consists of pairwise non-equivalent indecomposables if the underlying vector bundle of $\Ee_z$ is indecomposable for each $z\in Z$ and
\[
z\ne z'\quad\Longrightarrow\quad \Ee_z\not\sim_{H}\Ee_{z'}.
\]
\end{definition}

\begin{definition}\label{toric-type}
The polarized toric variety $(X,H)$ is of \emph{toric-finite} representation type if the set
\[
 \left\{
 \begin{array}{c}
 \text{indecomposable objects of }\aCM_T(X,H)
 \end{array}
 \right\}\big/\!\sim_H
\]
is finite. The polarized variety is of \emph{toric-tame} representation type if it is not toric-finite and, for every positive integer $r$, the indecomposable objects of rank $r$ in $\aCM_T(X,H)$, modulo $\sim_H$, are covered by finitely many algebraic families $\Ee_j\rightarrow X\times Z_j$ with $\dim Z_j\leq 1$, and possibly finitely many exceptional isomorphism classes. Finally, $(X,H)$ is of \emph{toric-wild} representation type if there exists a $\CC$-linear exact functor
\[
\Phi:\mathbf{mod}\CC \langle x,y\rangle \longrightarrow \aCM_T(X,H)
\]
such that
\begin{enumerate}
\item $M$ indecomposable implies that $\Phi(M)$ is indecomposable;
\item for all finite-dimensional $\CC\langle x,y\rangle$-modules $M,N$,
\[
  \Phi(M)\sim_H \Phi(N)\quad\Longleftrightarrow\quad M\cong N.
\]
\end{enumerate}
In other words, the functor $\Phi$ is a representation embedding.
\end{definition}

Let $S=S(e_0, \ldots, e_n)$ be a smooth rational normal scroll, the image of $\PP (\Ee)$ via the morphism defined by $\Oo_{\PP (\Ee)}(1)$, where $\Ee \cong \oplus_{i=0}^n \Oo_{\PP^1}(e_i)$ is a vector bundle of rank $n+1$ on $\PP^1$ with $0< e_0 \le \ldots \le e_n$. Letting $\pi : \PP (\Ee) \rightarrow \PP^1$ be the projection, we may denote by $H$ and $F$ the hyperplane section corresponding to $\Oo_{\PP(\Ee)}(1)$ and the fibre corresponding to $\pi^*\Oo_{\PP^1}(1)$ respectively. Then $\Pic (S)\cong \ZZ\langle H,F\rangle$ and $\omega_S \cong \Oo_S(-(n+1)H+(c-2)F)$, where $c:=\sum_{i=0}^n e_i$ is the degree of $S$. It is convenient to normalize the splitting type.  Put
\[
\Ee_0=\Ee\otimes\Oo_{\PP^1}(-e_0)=\bigoplus_{i=0}^{n}\Oo_{\PP^1}(\delta_i),\qquad \text{with }~~\delta_i=e_i-e_0
\]
and $H_0:=H-e_0F$. Then we have $S\cong \PP (\Ee_0)$
with $0=\delta_0\leq\delta_1\leq\cdots\leq\delta_n$. Set
\[
c_0:=\deg\Ee_0=\sum_{i=0}^{n}\delta_i=c-(n+1)e_0.
\]
We will simply denote $\Oo_S(aH+bF)=\Oo_S(aH_0+(b+ae_0)F)$ by $\Oo_S(a,d)$ with $d:=b+ae_0$. In particular, $\Oo_S(F)=\Oo_S(0,1)$ and $\Oo_S(H)=\Oo_S(1, e_0)$. A line bundle $\Ll=\Oo_S(a,d)=\Oo_S(aH_0+dF)$ is ample if and only if $a,d\ge 1$.

\begin{definition}
A vector bundle $\Ee$ on $S$ is $\Ll$-aCM (or, $(a,d)$-aCM) if
\[
\mathrm{H}^i\bigl(S,\Ee\otimes \Ll^{\otimes t}\bigr)=0
\qquad
\text{for all }t\in\ZZ\text{ and }0<i<n+1.
\]
If $\Ee$ is equipped with a linearization for the dense torus of $S$, it is called a toric $\Ll$-aCM bundle.
\end{definition}

\begin{lemma}[\cite{EH, MR}]\label{direct-images}
For integers $a,d$, the higher direct images of $\Oo_S(a,d)$ are given as follows. 
\begin{enumerate}
\item [(i)] If $a\ge 0$, then we have
\[
\pi_*\Oo_S(a,d) \cong \mathrm{Sym}^a(\Ee_0)\otimes\Oo_{\PP^1}(d) \quad \text{and} \quad R^j\pi_*\Oo_S(a,d)=0 \quad \text{for }~j>0.
\]
\item [(ii)] If $-n\leq a\leq-1$, then $R^j\pi_*\Oo_S(a,d)=0$ for every $j$.
\item [(iii)] If $a\leq-n-1$, then the only nonzero higher direct image is
\[
R^n\pi_*\Oo_S(a,d) \cong \mathrm{Sym}^{-a-n-1}(\Ee_0^\vee) \otimes\Oo_{\PP^1}(d-c_0).
\]
\end{enumerate}
\end{lemma}

\begin{remark}
Because the base $\PP^1$ has dimension one, Lemma~\ref{direct-images} implies that the only possible intermediate cohomology groups of a line bundle are $\mathrm{H}^1(-)$ and $\mathrm{H}^n(-)$. More precisely:
\begin{itemize}
\item for $a\geq0$, only $\mathrm{H}^0(-)$ and $\mathrm{H}^1(-)$ may be nonzero;
\item for $-n\leq a\leq-1$, all cohomology vanishes;
\item for $a\leq-n-1$, only $\mathrm{H}^n(-)$ and $\mathrm{H}^{n+1}(-)$ may be nonzero.
\end{itemize}
\end{remark}

When $n=1$, set $m=\delta_1$. Then the normalized rational normal scroll surface is the Hirzebruch surface $\FF_m=\PP\bigl(\Oo_{\PP^1}\oplus\Oo_{\PP^1}(m)\bigr)$, whose fan $\Sigma_m\subset N_{\RR}$ has rays generated by
\[
u_1=(1,0),\qquad u_2=(0,1),\qquad u_3=(-1,m),\qquad u_4=(0,-1).
\]
Let $D_i$ be the $T$-invariant prime divisor corresponding to $u_i$.  The principal divisors of the two coordinate characters give $D_1\sim D_3$ and $D_4\sim D_2+mD_3$. Setting $C:=D_2$ and $f:=D_1$, we have
\[
C^2=-m,\qquad C\cdot f=1,\qquad f^2=0, \qquad (C+mf)^2=m.
\]
In particular, we have $\Pic(\FF_m)=\ZZ ^{\oplus 2} \cong \ZZ \langle C, f\rangle$. For simplicity, we write
\[
\Oo_{\FF_m}(a,b):=\Oo_{\FF_m}(aC+bf).
\]
Viewing $\FF_m$ as a normalized rational normal scroll $S(0,m)$,  we obtain 
\[
\Oo_S(a,d)\cong \Oo_S(aH_0+dF)\cong \Oo_{\FF_m}(aC+(am+d)f)\cong \Oo_{\FF_m}(a,am+d).
\]
Note that a line bundle $\Oo _{\FF_m}(a,b)$ is ample if and only if it is very ample if and only if $a\ge 1$ and $d:=b-am\ge 1$. The canonical line bundle is $\omega_{\FF_m}\cong\Oo_{\FF_m}(-2,-m-2)$ and so there is a subcanonical polarization of $\FF_m$ if and only if $m=0,1$. The toric morphism $\pi:\FF_m\rightarrow \PP^1$ is induced by projection onto the first coordinate; its fibres have class $f$, while $C$ is the distinguished section of self-intersection $-m$. For $m=0$ we have $\FF_0\cong\PP^1\times\PP^1$. For $m=1$, $\FF_1$ is the toric blow-up of $\PP^2$ at a torus-fixed point, with $C$ the exceptional divisor.

Since the ruling $\pi$ is a submersion, it induces a surjective map $\pi _{\ast}: \Tt_{\FF_m} \rightarrow  \pi^\ast (\Tt_{\PP^1}) \cong \Oo _{\FF_m}(0,2)$. So from $\omega _{\FF_m}^\vee \cong \Oo _{\FF_m}(2,m+2)$ we get that $\Tt_{\FF_m}$ fits into an exact sequence
\begin{equation}\label{eqy1}
0 \to \Oo _{\FF_m}(2,m) \to \Tt_{\FF_m} \to \Oo _{\FF_m}(0,2)\to 0.
\end{equation}

\begin{remark}
When $n=1$, we consider $S$ as a Hirzebruch surface $\FF_m$, in which case we say that a vector bundle $\Ee$ on $\FF_m$ is $(a,b)$-arithmetically Cohen-Macaulay, or $(a,b)$-aCM for short, if it is arithmetically Cohen-Macaulay with respect to the polarization $\Oo_{\FF_m}(a,b)$, i.e. it is aCM with respect to $\Oo_S(a,b-am)$. 
\end{remark}

\section{The extension-weight covering construction}

Let $(X,H)$ be a polarized smooth projective toric variety with dense torus $T$ and character lattice $M$. Let $\Aa,\Bb\in\aCM_T(X,H)$, and assume that
\begin{equation}\label{general-orthogonality}
\mathrm{Hom}_X(\Aa,\Bb)=\mathrm{Hom}_X(\Bb,\Aa)=0
\end{equation}
and
\begin{equation}\label{general-simplicity}
\mathrm{End}_X(\Aa)=\mathrm{End}_X(\Bb)=\CC.
\end{equation}
Fix $T$-linearizations of $\Aa$ and $\Bb$. Write the weight decomposition
\begin{equation}\label{general-weight-decomposition}
W:=\mathrm{Ext}^1_X(\Bb,\Aa)=\bigoplus_{\lambda\in\Lambda}W_\lambda,
\end{equation}
where $\Lambda:=\{\lambda\in M\mid W_\lambda\neq 0\}$ is finite. For every $\lambda\in\Lambda$, choose a basis
\[
e_{\lambda,1},\ldots,e_{\lambda,m_\lambda} \quad\text{of }W_\lambda, \qquad m_\lambda:=\dim W_\lambda.
\]
Because $T$ is linearly reductive, there are natural identifications
\begin{equation}\label{general-equivariant-ext}
\mathrm{Ext}^1_T(\Bb_\psi,\Aa_\chi) \cong W_{\psi-\chi}.
\end{equation}

\begin{definition}\label{general-covering-quiver}
The \emph{extension-weight covering quiver} $\widetilde K(\Aa,\Bb)$ has vertex set
\[
\widetilde K(\Aa,\Bb)_0=\{A_\chi\mid\chi\in M\}
\sqcup \{B_\psi\mid\psi\in M\}.
\]
For every $\chi,\psi\in M$ and every basis vector $e_{\psi-\chi,r}\in W_{\psi-\chi}$, it has an arrow
\[
\alpha_{\chi,\psi,r}\colon B_\psi\to A_\chi.
\]
Thus the number of arrows from $B_\psi$ to $A_\chi$ is $\dim\mathrm{Ext}^1_T(\Bb_\psi,\Aa_\chi)$.
\end{definition}
The definition allows higher-dimensional weight spaces: these produce parallel arrows. In the multiplicity-free case, there is at most one arrow between any fixed pair of vertices.

\medskip
\noindent\textbf{Convention.}
Throughout, a \emph{finite patch} of an infinite quiver means a finite connected subquiver. A patch is called \emph{full} if it contains every arrow of the ambient quiver whose source and target belong to its vertex set. In the constructions below, $\Gamma^{\mathrm{sk}}$ denotes a patch containing only a selected skeleton of arrows, whereas $\Gamma$ denotes the full patch on the same vertex set.
\medskip

Let $\mathbf{Rep}_{\mathrm{fs}}(\widetilde K(\Aa,\Bb))$ denote the category of finite-support representations of the covering
quiver.

\begin{theorem}\label{general-covering}
Under assumptions \eqref{general-orthogonality} and \eqref{general-simplicity}, there is an exact fully faithful functor
\[
\Phi_{\Aa,\Bb}\colon\mathbf{Rep}_{\mathrm{fs}}(\widetilde K(\Aa,\Bb)) \to \aCM_T(X,H).
\]
For a finite-support representation $R$, the bundle $\Phi_{\Aa,\Bb}(R)=\Ee_R$ is the middle term of the equivariant extension
\begin{equation}\label{general-extension}
0\to \Aa(R) \to \Ee_R \to \Bb(R) \to 0,
\end{equation}
where
\[
\Aa(R):=\bigoplus_{\chi\in M}\Aa_\chi\otimes R(A_\chi),
\qquad
\Bb(R):=\bigoplus_{\psi\in M}\Bb_\psi\otimes R(B_\psi).
\]
Moreover: 
\begin{itemize}
\item [(i)] $\Phi_{\Aa,\Bb}$ reflects isomorphisms;
\item [(ii)] $R$ is indecomposable if and only if $\Ee_R$ is indecomposable;
\item [(iii)] $R$ is Schur if and only if $\Ee_R$ is Schur in the
      equivariant category;
\item [(iv)] for all finite-support representations $R,R'$, there is a natural injection
\[
\mathrm{Ext}^1_{\widetilde K(\Aa,\Bb)}(R,R')\hookrightarrow
\mathrm{Ext}^1_T(\Ee_R,\Ee_{R'}).
\]
\end{itemize}
The same conclusions hold after restricting $\Phi_{\Aa,\Bb}$ to the representation category of any finite subquiver $\Gamma \subset\widetilde K(\Aa,\Bb)$, with all arrows outside $\Gamma$ assigned the zero map.
\end{theorem}

\begin{proof}
Set $\Phi:=\Phi_{\Aa,\Bb}$. Since $R$ has finite support, both $\Aa(R)$ and $\Bb(R)$ are finite direct sums. Additivity of equivariant Ext gives
\begin{align}
\mathrm{Ext}^1_T(\Bb(R),\Aa(R)) &\cong \bigoplus_{\psi,\chi\in M} \mathrm{Ext}^1_T \bigl(\Bb_\psi\otimes R(B_\psi), \Aa_\chi\otimes R(A_\chi)\bigr) \notag\\
&\cong \bigoplus_{\psi,\chi\in M} \mathrm{Ext}^1_T(\Bb_\psi,\Aa_\chi) \otimes \Hom_{\CC}\bigl(R(B_\psi),R(A_\chi)\bigr).
 \label{general-ext-sum}
\end{align}
Using \eqref{general-equivariant-ext} and the chosen bases of the weight spaces, this becomes
\[
\mathrm{Ext}^1_T(\Bb(R),\Aa(R)) \cong \bigoplus_{\alpha:B_\psi\rightarrow A_\chi} \CC e_\alpha \otimes \Hom_{\CC}\bigl(R(B_\psi),R(A_\chi)\bigr),
\]
where $e_\alpha$ denotes the basis vector corresponding to the arrow $\alpha$. Let
\[
R_\alpha\colon R(B_\psi)\to R(A_\chi)
\]
be the linear map assigned to $\alpha$. Define
\begin{equation}\label{general-extension-class}
\xi_R:=\sum_{\alpha}e_\alpha\otimes R_\alpha \in\mathrm{Ext}^1_T(\Bb(R),\Aa(R)).
\end{equation}
The class $\xi_R$ determines, up to equivariant equivalence, the extension \eqref{general-extension}. We define
\[
\Phi(R):=\Ee_R.
\]
Both $\Aa(R)$ and $\Bb(R)$ are $H$-aCM. Since the category of $H$-aCM bundles is closed under extensions, $\Ee_R$ is also $H$-aCM. Indeed, after tensoring \eqref{general-extension} by $\Oo_X(tH)$, the cohomology long exact sequence gives
\[
\mathrm H^i\bigl(X,\Ee_R(tH)\bigr)=0,  \qquad 0<i<\dim X,\ t\in\ZZ.
\]
Thus $\Ee_R\in\aCM_T(X,H)$. 

From \eqref{general-orthogonality}, we obtain
\begin{equation}\label{cross-hom-vanishing}
\Hom_T(\Aa_\chi,\Bb_\psi) = \Hom_T(\Bb_\psi,\Aa_\chi) =0
\end{equation}
for all $\chi,\psi\in M$. Since $\Aa$ and $\Bb$ are simple as ordinary bundles, their endomorphism spaces consist only of scalar identities. The identity has torus weight zero. Consequently,
\begin{equation}\label{diagonal-hom}
\Hom_T(\Aa_\chi,\Aa_{\chi'}) =\begin{cases} \CC,&\chi=\chi',\\  0,&\chi\neq\chi',\end{cases}
\end{equation}
and similarly for $\Bb$. It follows that equivariant maps
\[
f_A\colon \Aa(R)\to \Aa(R') \quad \text{and}\quad  f_B\colon \Bb(R)\to \Bb(R')
\]
are uniquely determined by collections
\[
f_{A,\chi}\colon R(A_\chi)\to R'(A_\chi)\quad \text{and} \quad  f_{B,\psi}\colon R(B_\psi)\to R'(B_\psi),
\]
respectively.

Let $\varphi\colon R\to R'$ be a morphism of quiver representations. Its vertex maps define equivariant maps
\[
\varphi_A\colon \Aa(R)\longrightarrow \Aa(R'), \qquad \varphi_B\colon \Bb(R)\longrightarrow \Bb(R').
\]
The quiver-morphism identities say that
\begin{equation}\label{quiver-morphism-condition}
\varphi_{A,\chi}R_\alpha  = R'_\alpha\varphi_{B,\psi}
\end{equation}
for every arrow $\alpha\colon B_\psi\to A_\chi$. Pushout of $\xi_R$ along $\varphi_A$ and pullback of $\xi_{R'}$ along $\varphi_B$ give two classes in $\mathrm{Ext}^1_T(\Bb(R),\Aa(R'))$. Their components at $\alpha$ are respectively
\[
e_\alpha\otimes\bigl(\varphi_{A,\chi}R_\alpha\bigr) \quad\text{and}\quad
e_\alpha\otimes \bigl(R'_\alpha\varphi_{B,\psi}\bigr).
\]
Therefore, \eqref{quiver-morphism-condition} gives
\[
(\varphi_A)_*\xi_R= (\varphi_B)^*\xi_{R'}.
\]
The standard morphism-of-extensions criterion consequently produces a morphism
\[
\Phi_{\Aa,\Bb}(\varphi)\colon \Ee_R\to \Ee_{R'}
\]
fitting into a commutative diagram
\[
\begin{tikzcd}
0\ar[r]&\Aa(R)\ar[r]\ar[d,"\varphi_A"]
&\Ee_R\ar[r]\ar[d,"\Phi_{\Aa,\Bb}(\varphi)"]
&\Bb(R)\ar[r]\ar[d,"\varphi_B"]&0\\
0\ar[r]&\Aa(R')\ar[r]
&\Ee_{R'}\ar[r]
&\Bb(R')\ar[r]&0.
\end{tikzcd}
\]
This middle vertical map is unique. Indeed, the difference of two such lifts factors through a morphism $\Bb(R)\rightarrow \Aa(R')$, which is zero by \eqref{cross-hom-vanishing}. Uniqueness shows that identities and compositions are preserved. Hence
$\Phi$ is a well-defined functor.

\begin{claim}
The functor $\Phi$ is exact and fully faithful.
\end{claim}
\begin{claimproof}
Let $f\colon \Ee_R\rightarrow \Ee_{R'}$ be an arbitrary equivariant morphism. Consider the composite
\[
\Aa(R)\to \Ee_R \xrightarrow{~f~}\Ee_{R'} \to \Bb(R').
\]
It vanishes by \eqref{cross-hom-vanishing}. Thus $f$ restricts to a map
\[
f_A\colon \Aa(R)\to \Aa(R')
\]
and induces a map on the quotients
\[
f_B\colon \Bb(R)\to \Bb(R').
\]
By \eqref{diagonal-hom}, these maps are collections of vertex maps $f_{A,\chi}$ and $f_{B,\psi}$. Since $f$ is a morphism between the two extensions, we have $(f_A)_*\xi_R=(f_B)^*\xi_{R'}$. Taking the component corresponding to an arrow $\alpha\colon B_\psi\rightarrow A_\chi$, and using the linear independence of the chosen basis elements \(e_\alpha\), yields $f_{A,\chi}R_\alpha = R'_\alpha f_{B,\psi}$. Therefore, the vertex maps define a quiver morphism $\widetilde f\colon R\rightarrow R'$. The preceding construction gives $\Phi_{\Aa,\Bb}(\widetilde f)=f$, by uniqueness of the lift. Hence the functor is full.

If a quiver morphism is sent to zero, then all its induced vertex maps are zero, and hence the original quiver morphism is zero. Therefore, the functor is faithful. We have proved the natural isomorphism
\[
\mathrm{Hom}_{\widetilde K(\Aa,\Bb)}(R,R')\xrightarrow{\ \cong \ } \mathrm{Hom}_T(\Ee_R,\Ee_{R'}).
\]   
Consider a short exact sequence of finite-support quiver representations:
\[
0\to R' \xrightarrow{~~u~~}R \xrightarrow{~~v~~}R'' \to 0.
\]
Exactness is tested at each vertex, so there are exact sequences
\[
0\to \Aa(R') \xrightarrow{~~u_A~~}\Aa(R) \xrightarrow{~~v_A~~}\Aa(R'') \to 0
\]
and similarly for $\Bb$. Functoriality gives the commutative diagram
\[
\begin{tikzcd}[column sep=3.2em]
&0\ar[d]&0\ar[d]&0\ar[d]&\\
0\ar[r]&\Aa(R')\ar[r]\ar[d,"u_A"]
&\Ee_{R'}\ar[r]\ar[d,"\Phi(u)"]
&\Bb(R')\ar[r]\ar[d,"u_B"]&0\\
0\ar[r]&\Aa(R)\ar[r]\ar[d,"v_A"]
&\Ee_R\ar[r]\ar[d,"\Phi(v)"]
&\Bb(R)\ar[r]\ar[d,"v_B"]&0\\
0\ar[r]&\Aa(R'')\ar[r]\ar[d]
&\Ee_{R''}\ar[r]\ar[d]
&\Bb(R'')\ar[r]\ar[d]&0\\
&0&0&0&
\end{tikzcd}
\]
whose rows and outer columns are exact. The $3\times3$ lemma in \cite[Corollary 3.6]{Buehler} implies that the middle column is exact:
\[
0\to \Ee_{R'} \to \Ee_R \to \Ee_{R''} \to 0.
\]
Thus $\Phi$ is exact.
\end{claimproof}

For every $R$, full faithfulness gives
\[
\mathrm{End}_{\widetilde K(\Aa,\Bb)}(R) \cong \mathrm{End}_T(\Ee_R).
\]
Hence $R$ is Schur if and only if $\Ee_R$ is equivariantly Schur.

A nontrivial direct-sum decomposition produces a nontrivial idempotent and conversely. Since the endomorphism rings are isomorphic, $R$ is indecomposable if and only if $\Ee_R$ is indecomposable. Full faithfulness also implies that the functor reflects isomorphisms.

Exactness gives a natural homomorphism
\[
\mathrm{Ext}^1_{\widetilde K(\Aa,\Bb)}(R,R') \to \mathrm{Ext}^1_T(\Ee_R,\Ee_{R'}).
\]
Suppose that an extension $0\rightarrow R' \rightarrow S \xrightarrow{~p~}R \rightarrow 0$ is sent to a split extension. Then there is an equivariant section $s\colon \Ee_R\rightarrow \Ee_S$ with $\Phi(p)\circ s=\mathrm{id}_{\Ee_R}$. By fullness, there is a quiver morphism $\sigma\colon R\rightarrow S$ such that $s=\Phi(\sigma)$. Hence
\[
\Phi(p\circ\sigma)= \Phi(p)\circ\Phi(\sigma) = \mathrm{id}_{\Ee_R} = \Phi(\mathrm{id}_R).
\]
Faithfulness of $\Phi$ now gives $p\circ\sigma=\mathrm{id}_R$. Thus the original quiver extension splits. The homomorphism on $\mathrm{Ext}^1$-groups is therefore injective.

Finally, assigning zero to the arrows outside a finite subquiver defines an exact fully faithful embedding of its representation category into the finite-support representation category of the covering quiver. Restricting $\Phi$ proves the final assertion.
\end{proof}

\begin{remark}
For $\tau\in M$, translation by $\tau$ is the automorphism of $\widetilde K(\Aa,\Bb)$ defined by
\[
A_\chi\mapsto A_{\chi+\tau}, \qquad B_\psi\mapsto B_{\psi+\tau}.
\]
If $R[\tau]$ denotes the translated representation, then
\[
\Phi_{\Aa,\Bb}(R[\tau]) \cong_T \Phi_{\Aa,\Bb}(R)\otimes\CC_\tau.
\]
Thus a character twist of the resulting bundle corresponds exactly to a common translation of the support of the covering-quiver representation.
\end{remark}

\begin{corollary}\label{general-covering-wildness}
Suppose that a finite subquiver $\Gamma\subset\widetilde K(\Aa,\Bb)$ admits an exact representation embedding
\[
\Psi\colon \mathbf{mod}\CC\langle x,y\rangle \to \Rep(\Gamma).
\]
Assume, for objects in the image of $\Psi$, that
\[
\Ee_{\Psi(U)} \cong_T  \Ee_{\Psi(V)}(qH)\otimes\CC_\chi
\]
implies $q=0$, $\chi=0$ and $U\cong V$. Then $(X,H)$ is toric-wild.
\end{corollary}

\begin{proof}
The composite
\[
\Phi_{\Aa,\Bb}\circ\Psi\colon \mathbf{mod}\CC\langle x,y\rangle \longrightarrow \aCM_T(X,H)
\]
is exact. Since $\Phi_{\Aa,\Bb}$ is fully faithful, it preserves indecomposable objects and reflects equivariant isomorphisms. The additional hypothesis shows that it also reflects isomorphism modulo polarization and character twists. Hence it is a representation embedding in the sense of toric wildness.
\end{proof}

\begin{proposition}\label{one-sided-covering}
Let $\Aa,\Bb\in\aCM_T(X,H)$ satisfy
\[
\End_X(\Aa)=\End_X(\Bb)=\CC, \qquad \Hom_X(\Aa,\Bb)=0.
\]
After fixing the linearizations, bases, and equivariant cocycle representatives used in the construction of $\widetilde K(\Aa,\Bb)$, the extension construction of Theorem~\ref{general-covering} defines an exact faithful functor
\[
\Phi_{\Aa,\Bb}^{\mathrm{os}}\colon \Rep_{\mathrm{fs}}\bigl(\widetilde K(\Aa,\Bb)\bigr) \to \aCM_T(X,H).
\]
It preserves indecomposability and reflects equivariant isomorphisms, even when $\Hom_X(\Bb,\Aa)\neq0$. More precisely, for finite-support representations $R,R'$ there is a split exact sequence
\begin{equation}\label{one-sided-Hom-sequence}
0\to\Hom_T\bigl(\Bb(R),\Aa(R')\bigr) \to \Hom_T(\Ee_R,\Ee_{R'}) \to \Hom_{\widetilde K(\Aa,\Bb)}(R,R') \to 0.
\end{equation}
The kernels in \eqref{one-sided-Hom-sequence} form a square-zero ideal. In particular,
\[
\End_T(\Ee_R)\big/ \Hom_T\bigl(\Bb(R),\Aa(R)\bigr)\cong \End_{\widetilde K(\Aa,\Bb)}(R).
\]
The same conclusions hold after restriction to any finite patch of the covering quiver.
\end{proposition}

\begin{proof}
The construction of the extension class
\[
\xi_R = \sum_\alpha e_\alpha\otimes R_\alpha \in \Ext_T^1\bigl(\Bb(R),\Aa(R)\bigr),
\]
the verification that its middle term $\Ee_R$ is $H$-aCM, and the proofs of faithfulness and exactness are the same as in Theorem~\ref{general-covering}. The only difference is that a morphism between two extensions is no longer uniquely determined by its maps on the subobject and the quotient.

To define the functor unambiguously, use the equivariant cocycle representatives fixed in the statement. A quiver morphism $f:R\rightarrow R'$ gives block-diagonal maps
\[
f_A:\Aa(R)\to\Aa(R'), \qquad f_B:\Bb(R)\to\Bb(R'),
\]
and the quiver-morphism identities say that these maps commute with the chosen upper-triangular transition matrices. We define $\Phi_{\Aa,\Bb}^{\mathrm{os}}(f)$ to be this distinguished block-diagonal lift. Such lifts preserve identities and compositions. The $3\times3$ argument in the proof of Theorem~\ref{general-covering} then proves exactness.

It remains to determine the additional morphisms. Let $g:\Ee_R\rightarrow \Ee_{R'}$ be an arbitrary equivariant morphism. The composite
\[
\Aa(R)\to \Ee_R \xrightarrow{g}\Ee_{R'} \to \Bb(R')
\]
vanishes because $\Hom_X(\Aa,\Bb)=0$. Hence $g$ restricts to a map on the distinguished subobjects and induces a map on the quotients. As in the proof of Theorem~\ref{general-covering}, the simplicity of $\Aa$ and $\Bb$ shows that these maps form a morphism $\overline g:R\rightarrow R'$ of covering-quiver representations. This gives the surjection in \eqref{one-sided-Hom-sequence}; the distinguished lift described above gives a splitting.

The morphism $g$ lies in the kernel precisely when it is zero on the subobject and on the quotient. Equivalently, it factors uniquely as
\[
\Ee_R\xrightarrow{\pi_R}\Bb(R) \xrightarrow{h}\Aa(R') \xrightarrow{\iota_{R'}}\Ee_{R'}
\]
for some $h\in\Hom_T\bigl(\Bb(R),\Aa(R')\bigr)$. This proves \eqref{one-sided-Hom-sequence}.

These kernels form a square-zero ideal. Indeed, for two composable kernel morphisms one has
\[
(\iota_{R''}h'\pi_{R'}) (\iota_{R'}h\pi_R) = \iota_{R''}h' (\pi_{R'}\iota_{R'}) h\pi_R =0.
\]
Consequently,
\[
\End_T(\Ee_R)\big/ \Hom_T\bigl(\Bb(R),\Aa(R)\bigr) \cong \End_{\widetilde K(\Aa,\Bb)}(R).
\]
If $R$ is indecomposable, then $\End_{\widetilde K(\Aa,\Bb)}(R)$ is local. Since its kernel in $\End_T(\Ee_R)$ is square-zero, $\End_T(\Ee_R)$ is also local. Thus $\Ee_R$ is indecomposable.

Finally, an equivariant isomorphism $\Ee_R\cong_T\Ee_{R'}$ induces an isomorphism $R\cong R'$ after passing to the quotient in \eqref{one-sided-Hom-sequence}. Therefore the functor reflects equivariant isomorphisms. The proof for a finite patch is identical.
\end{proof}


\section{Smooth quadric surface}\label{quadratic}

Let $Q=\FF_0$ be a smooth quadric surface with homogeneous coordinates $[x_0:x_1: y_0:y_1]$ and fix a polarization $\Oo_Q(H)\cong \Oo_Q(a,b)$ with $a,b>0$. Set
\begin{equation}\label{AB-Q}
\Aa:=\Oo_Q(a-1,-1), \qquad \Bb:=\Oo_Q(-1,b-1).
\end{equation}
Both $\Aa$ and $\Bb$ are $H$-aCM, as is every extension of $\Bb$ by $\Aa$. In fact, the full subcategory of $H$-aCM bundles on $Q$ is closed under extensions. There is a natural isomorphism
\begin{equation}\label{AB-ext}
\Ext_Q^1(\Bb,\Aa)\cong \mathrm{H}^0\bigl(\Oo_{\PP^1}(a)\bigr) \otimes \mathrm{H}^0\bigl(\Oo_{\PP^1}(b-2)\bigr)^\vee
\end{equation}
with dimension $m:=(a+1)(b-1)$. Moreover, we have
\[
\Hom_Q(\Bb,\Aa)=0, \qquad \Hom_Q(\Aa,\Bb)=0.
\]
Since $\Aa$ and $\Bb$ are line bundles, they are simple. Hence
\[
\End_Q(\Aa)=\End_Q(\Bb)=\CC,
\]
and $(\Aa,\Bb)$ satisfies all the hypotheses of
Theorem~\ref{general-covering}.
Each factor of the tensor product \eqref{AB-ext} has one-dimensional weight spaces indexed by $0\le i \le a$ and $0\le j \le b-2$ so that one has
\begin{equation}\label{weight-decomp}
\Ext_Q^1(\Bb,\Aa)=\bigoplus_{i=0}^{a}\bigoplus_{j=0}^{b-2}\CC_{\mu_{i\!j}},
\end{equation}
where all characters $\mu_{i\!j}\in M$ are distinct. Up to a common
translation and an integral change of basis in $M$, one may regard the set $\left\{\mu_{i\!j}\right\}_{i,j}$ as the rectangular set 
\begin{equation}\label{weight-domain}
\Lambda_{a,b}:=\left\{\mu_{i\!j}\right\}_{i,j} \cong \left\{(i,j)~|~0\leq i\leq a,\ 0\leq j\leq b-2\right\}.
\end{equation}

For a $T$-equivariant sheaf $\Ff$ and a character $\chi\in M$, write $\Ff_{\chi}:=\Ff\otimes \CC_{\chi}$. Then equivariant extension classes satisfy
\begin{equation}\label{equiv-ext}
\Ext_T^1(\Bb_\psi,\Aa_\chi)\cong \Ext_Q^1(\Bb,\Aa)_{\psi-\chi},
\end{equation}
which is thus one-dimensional precisely when $\psi-\chi\in\Lambda_{a,b}$, and is zero otherwise. 

Let $\widetilde K_{a,b}:=\widetilde K(\Aa,\Bb)$ be the
extension-weight covering quiver of
Definition~\ref{general-covering-quiver}. Since
\eqref{weight-decomp} is multiplicity-free, its vertices are
\[
Q_0=\left\{A_\chi~\mid~\chi\in M\right\} ~\amalg ~\left\{B_\psi~\mid~\psi\in M\right \}
\]
and it has one arrow $B_\psi\rightarrow A_\chi$ precisely when
$\psi-\chi\in\Lambda_{a,b}$. Equivalently, the arrows leaving
$B_\psi$ are
\[
B_\psi\longrightarrow A_{\psi-\mu_{i\!j}},
\qquad 0\leq i\leq a,\quad 0\leq j\leq b-2.
\]
Thus each $B_\psi$ has exactly $m$ outgoing arrows, and each
$A_\chi$ has exactly $m$ incoming arrows.

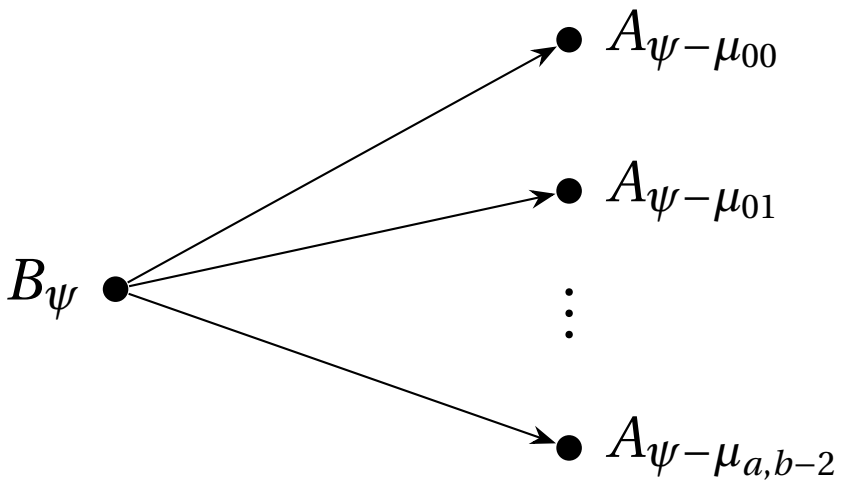
\begin{figure}[ht]
\centering
\begin{tikzpicture}[
  vertex/.style={circle,fill=black,inner sep=1.7pt},
  >=Stealth
]
\node[vertex,label=left:$B_\psi$] (B) at (0,0) {};
\node[vertex,label=right:$A_{\psi-\mu_{00}}$] (A00) at (3,1.65) {};
\node[vertex,label=right:$A_{\psi-\mu_{01}}$] (A01) at (3,0.65) {};
\node at (3,-0.05) {$\vdots$};
\node[vertex,label=right:$A_{\psi-\mu_{a,b-2}}$] (Aab) at (3,-1.05) {};
\draw[->] (B) -- (A00);
\draw[->] (B) -- (A01);
\draw[->] (B) -- (Aab);
\end{tikzpicture}
\caption{The arrows leaving a fixed $B_{\psi}$-vertex in $\widetilde{K}_{a,b}$.}
\label{fig:covering-star}
\end{figure}

\begin{proposition}\label{ten-vertex}
For $a,b \ge 2$, there exists a toric $(a,b)$-aCM vector bundle $\Ee$ on $Q$ such that 
\[
\End_T(\Ee)=\CC, \qquad \dim_\CC\Ext_T^1(\Ee,\Ee)\geq3.
\]
\end{proposition}

\begin{proof}
Since $a,b\ge 2$, the rectangle $\Lambda_{a,b}$ contains three collinear weights, e.g. $\{ \mu_{00}, \mu_{10}, \mu_{20}\}$. Changing the linearization translates all weights by a common character $\mu_{00}$, so we may subtract $\mu_{00}$ from every weight. Then the three selected weights become $\{ 0,\delta, 2\delta\}$ for $\delta:=\mu_{10}-\mu_{00}$. Since $\delta$ is primitive, one may choose a basis of $M$ whose first basis vector is $\delta$. In that basis the three weights are $\{(0,0), (1,0), (2,0)\}$. 

Let $\Gamma^{\mathrm{sk}}$ be the finite subquiver with four consecutive
$B$-vertices $B_i:=B_{i\delta}$, $0\leq i\leq3$, and six consecutive
$A$-vertices $A_j:=A_{j\delta}$, $-2\leq j\leq3$, retaining only the
arrows corresponding to the three selected weights. Thus each $B_i$
has arrows to $A_i,A_{i-1},A_{i-2}$.

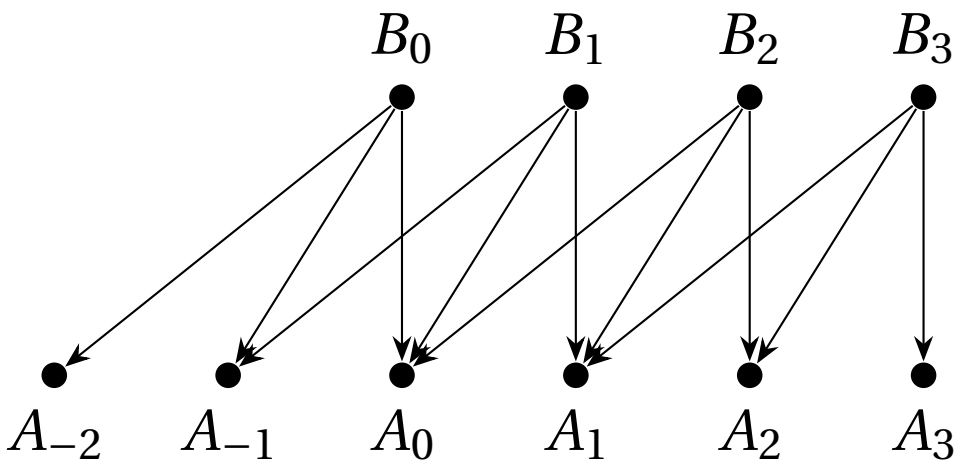
\begin{figure}[ht]
\centering
\begin{tikzpicture}[
  vertex/.style={circle,fill=black,inner sep=1.7pt},
  >=Stealth,
  scale=.92
]
\node[vertex,label=below:$A_{-2}$] (Am2) at (0,0) {};
\node[vertex,label=below:$A_{-1}$] (Am1) at (1.25,0) {};
\node[vertex,label=below:$A_0$] (A0) at (2.5,0) {};
\node[vertex,label=below:$A_1$] (A1) at (3.75,0) {};
\node[vertex,label=below:$A_2$] (A2) at (5,0) {};
\node[vertex,label=below:$A_3$] (A3) at (6.25,0) {};
\node[vertex,label=above:$B_0$] (B0) at (2.5,2) {};
\node[vertex,label=above:$B_1$] (B1) at (3.75,2) {};
\node[vertex,label=above:$B_2$] (B2) at (5,2) {};
\node[vertex,label=above:$B_3$] (B3) at (6.25,2) {};
\draw[->] (B0) -- (A0);
\draw[->] (B0) -- (Am1);
\draw[->] (B0) -- (Am2);
\draw[->] (B1) -- (A1);
\draw[->] (B1) -- (A0);
\draw[->] (B1) -- (Am1);
\draw[->] (B2) -- (A2);
\draw[->] (B2) -- (A1);
\draw[->] (B2) -- (A0);
\draw[->] (B3) -- (A3);
\draw[->] (B3) -- (A2);
\draw[->] (B3) -- (A1);
\end{tikzpicture}
\caption{The skeleton $\Gamma^{\mathrm{sk}}$ with $10$ vertices and $12$ arrows.}
\label{ten-vertex-quiver}
\end{figure}

\noindent If the full weight rectangle gives additional arrows between
these vertices, their maps are set equal to zero. The last assertion of
Theorem~\ref{general-covering} applies to this selected skeleton.

Let $\alpha$ be the all-one dimension vector. Then
$q_{\Gamma^{\mathrm{sk}}}(\alpha)=10-12=-2$. Let $R$ assign a
one-dimensional vector space to every vertex and a nonzero map to every
arrow. Connectivity gives $\End_{\Gamma^{\mathrm{sk}}}(R)=\CC$.
Since $\Gamma^{\mathrm{sk}}$ is acyclic and therefore hereditary,
\[
\dim_\CC\Ext_{\Gamma^{\mathrm{sk}}}^1(R,R)=3.
\]
The associated extension is
\[
0\longrightarrow\bigoplus_{j=-2}^{3}\Aa_j \longrightarrow\Ee_R \longrightarrow\bigoplus_{i=0}^{3}\Bb_i \longrightarrow0.
\]
By Theorem~\ref{general-covering}, its middle term is a toric
$(a,b)$-aCM bundle of rank $10$, and
\[
\End_T(\Ee_R)=\CC,
\qquad
\Ext_{\Gamma^{\mathrm{sk}}}^1(R,R)\hookrightarrow
\Ext_T^1(\Ee_R,\Ee_R),
\]
proving the assertion.
\end{proof}

\begin{theorem}\label{toric-wild-Q}
The polarized toric surface $\bigl(Q,\Oo_Q(a,b)\bigr)$ is toric-wild for $a,b\ge 2$. 
\end{theorem}

\begin{proof}
Fix the Schur representation $R$ constructed in
Proposition~\ref{ten-vertex}. Since
$\dim_{\CC}\Ext_{\Gamma^{\mathrm{sk}}}^1(R,R)=3$,
the standard universal self-extension construction in \cite[Theorem 5.3]{HH-Veronese} gives an exact representation embedding
\[
\mathbf{mod} \CC\langle x,y\rangle \longrightarrow \Filt_{\Gamma^{\mathrm{sk}}}(R),
\]
where $\mathbf{Filt}_{\Gamma^{\mathrm{sk}}}(R)$ is the category of representations with
a finite filtration whose factors are isomorphic to $R$.  Composing with
the exact fully faithful functor of
Theorem~\ref{general-covering}, one obtains a functor
\[
\mathbf{mod} \CC\langle x,y\rangle \longrightarrow\aCM_T\bigl(Q,\Oo_Q(a,b)\bigr).
\]
It preserves indecomposability and reflects equivariant isomorphisms, modulo $H$-twists and character twists. Indeed, full faithfulness shows that distinct quiver isomorphism classes give distinct equivariant bundles. Suppose 
\[
\Ee_{R'}\cong_T\Ee_R(q\!a,q\!b)\otimes\CC_\chi.
\]
From $c_1(\Ee_R)=6n\,c_1(\Aa)+4n\,c_1(\Bb)$ for some $n$, one gets $q=0$. A character twist by $\chi$ translates the entire finite support of the covering representation by $\chi$. We normalize the support by fixing, for example, the character of $B_0$ to be zero. A nonempty finite subset of a torsion-free lattice cannot be invariant under a nonzero translation, showing that $\chi=0$. Then full faithfulness in Theorem~\ref{general-covering} gives $R\cong R'$. This completes the proof.
\end{proof}

\begin{remark}
Although Theorem \ref{toric-wild-Q} automatically implies that $\bigl(Q,\Oo_Q(a,b)\bigr)$ is geometrically toric-wild, one can show it directly as follows. Since $\alpha$ is an imaginary non-isotropic Schur root, the Schofield homogeneity theorem in \cite[Theorem 3.8]{Scho} implies that $n\alpha$ is a Schur root for every $n\geq1$. The representation variety $\Rep (\Gamma^{\mathrm{sk}}, n\alpha)$ has dimension $12\times  \dim (\mathrm{Mat}_{n\times n}(\CC))=12n^2$, while the effective base-change group has dimension $10\times \dim (\mathrm{Gl}_n(\CC))-1=10n^2-1$. Therefore the Schur moduli space $\Mm_{\Gamma^{\mathrm{sk}}}^{\mathrm{Sch}}(n\alpha)$ has dimension
\[
12n^2-(10n^2-1)=2n^2+1=1-q_{\Gamma^{\mathrm{sk}}}(n\alpha).
\]
Every such representation produces an indecomposable toric $(a,b)$-aCM bundle of rank $10n$. Full faithfulness shows that distinct quiver isomorphism classes give distinct equivariant bundles. Thus we have constructed, for every $n$, a family of dimension $2n^2+1$ of pairwise non-equivalent indecomposable toric $(a,b)$-aCM bundles, proving the geometric toric-wildness.
\end{remark}

\begin{definition}
A polarized toric variety is of \emph{toric-countable type} if, modulo polarization and character twists, it has infinitely many indecomposable toric aCM bundles over all ranks but only finitely many in every fixed rank. It is \emph{strictly toric-tame} if genuine one-dimensional families of toric indecomposables occur.
\end{definition}

\begin{proposition}\label{pol-(1,2)}
The polarized toric surface $\bigl(\FF_0,\Oo_Q(a,b)\bigr)$ with $(a,b)\in \{(1,2), (2,1)\}$ is toric-countable. Indeed, it has only finitely many indecomposable toric $(a,b)$-aCM bundles in each fixed rank, modulo polarization and character twists. In particular, it is toric-tame. 
\end{proposition}

\begin{proof}
Without loss of generality, let us fix the polarization $\Oo_Q(H)\cong \Oo_Q(1,2)$, and we have $\Aa\cong \Oo_Q(0,-1)$ and $\Bb\cong \Oo_Q(-1,1)$ in \eqref{AB-Q}. By \cite[Theorem 1]{FM}, up to an $H$-twist and finitely many exceptional line bundles, every indecomposable $(1,2)$-aCM bundle $\Gg$ admits an extension
\begin{equation}\label{FM-ext}
0\to  \Aa^{\oplus p}\to \Gg \to \Bb^{\oplus q}\to 0,
\end{equation}
for $|p-q|\le 1$. Here, we have
\[
\Ext_Q^1(\Bb,\Aa)\cong \mathrm{H}^1(\Oo_Q(1,-2))\cong\CC^2,
\]
so~\eqref{FM-ext} is governed by the two-arrow Kronecker quiver $K_2$.  

By the classical classification of representations of the two-arrow Kronecker quiver in \cite[VIII.2.4(a) and VIII.2.11]{ASS} and \cite[Chapter 2]{Ringel2}, there are exactly three types of indecomposable representations of $K_2$: the preprojectives $\mathrm{P}_n$, the preinjectives $\mathrm{I}_n$, and the regular objects $\mathrm{R}_n(\lambda)$ with $\lambda\in\PP^1$. Note that the dimension vectors of these are
\[
\dim \mathrm{P}_n=(n,n+1),\qquad \dim \mathrm{I}_n=(n+1,n),\qquad \dim \mathrm{R}_n(\lambda)=(n,n).
\]
On an affine chart one may write
\[
\mathrm{R}_n(\lambda)=\bigl(I_n,J_n(\lambda)\bigr),
\]
where $J_n(\lambda)$ is the Jordan block with eigenvalue $\lambda$.
The families $\{R_n(\lambda)\}_{\lambda\in\PP^1}$ account for ordinary
tameness in \cite{FM}.

Now, the weight rectangle $\Lambda_{1,2}$ has two elements $\left\{\mu_{00}=0, \mu_{10}=:\delta\right\}$, up to translating by $\mu_{00}$, and one has
\[
\Ext_Q^1(\Bb,\Aa)=\CC x_0\oplus\CC x_1,\qquad \text{ with }\mathrm{wt}(x_i)=\mu_{i0},
\]
A representation $(X_0,X_1):V\rightrightarrows W$ is toric exactly when there exist decompositions
\[
V=\bigoplus_{\chi\in M}V_\chi, \qquad W=\bigoplus_{\chi\in M}W_\chi
\]
such that $X_0(V_\chi)\subseteq W_\chi$ and $X_1(V_\chi)\subseteq W_{\chi-\delta}$ for every $\chi\in M$. Here $X_1$ lowers the character by $\delta$, so the grading condition is $X_1(V_\chi)\subseteq W_{\chi-\delta}$. Setting $A_k:=A_{-k\delta}$ and $B_k:=B_{-k\delta}$, there are arrows
\[
B_k\to A_k~~ \text{ and }~~B_k\to A_{k+1}
\]
so that the corresponding connected component has the shape
\[
\cdots  \rightarrow A_{k-1} \leftarrow B_{k-1} \rightarrow A_k \leftarrow B_k \rightarrow A_{k+1} \leftarrow \cdots.
\]
Note that the components are indexed by the cosets of $M/\ZZ\delta$, and a common character twist translates any other component to the displayed component. Since $V$ and $W$ are finite-dimensional, every connected component of the support of an indecomposable representation is a Dynkin quiver of type $A_N$. Moreover, a one-dimensional vector space is assigned to each vertex of a consecutive interval with nonzero maps between them. Thus such an interval has either one more $A$-vertex, one more $B$-vertex, or equally many vertices of the two kinds. In the first two cases the corresponding representation is $\mathrm{P}_n$ or $\mathrm{I}_n$, respectively. In the last case, the two possible endpoint patterns give $\mathrm{R}_n(0)$ and $\mathrm{R}_n(\infty)$. For example, if the component is
\[
A_0\leftarrow B_0 \rightarrow A_1 \leftarrow \cdots \leftarrow B_{n-1},
\]
then one can set $A_i:=\CC f_i$ and $B_i=\CC e_i$. Then after normalization one has
\[
X_0(e_i)=f_i, \qquad X_1(e_j)=f_{j+1}
\]
for $0\le i \le n-1$ and $0\le j \le n-2$, and $X_1(e_{n-1})=0$. This is the case for $\mathrm{R}_n(0)$. The same argument also proves the uniqueness of these gradings up to a common character shift.
\end{proof}

\begin{remark}
In fact, the proof of Proposition \ref{pol-(1,2)} shows that there exist exactly two indecomposable toric $(1,2)$-aCM vector bundles of rank $r$ on $Q$ for each $r \ge 2$. In case $r=1$, there are five $(1,2)$-aCM line bundles, up to twist,
\[
\Oo_Q(0,-1), \quad \Oo_Q, \quad \Oo_Q(0,1),\quad  \Oo_Q(0,2), \quad \Oo_Q(0,3).
\]
\end{remark}

\begin{remark}
In the proof of Proposition \ref{pol-(1,2)}, one can see the regular case $\mathrm{R}_n(\lambda)$ directly. After removing the common weight, the torus action is given by $[u:v]\mapsto[u:t^\delta v]$ with fixed points $[1:0]$ and $[0:1]$. For $n=1$, one has $\mathrm{R}_1([u:v])=(u,v)$ for $[u:v]\in\PP^1$. For general $n$, the nilpotent Jordan chain in $\mathrm{R}_n(0)=(I_n,J_n(0))$ can be graded successively so that $I_n$ has degree zero and $J_n(0)$ has degree $-\delta$. For
$\lambda\in\CC^\times$,
\[
J_n(\lambda)=\lambda I_n+J_n(0)
\]
has simultaneously a nonzero degree-zero part and a degree-$-\delta$ part, so it cannot be homogeneous of degree $-\delta$. Interchanging the two arrows gives $\mathrm{R}_n(\infty)$.
\end{remark}


\section{Hirzebruch surfaces}\label{Hirzebruch}
In this section, we apply the same method to general Hirzebruch surfaces $\FF_m$ with polarization $\Oo_{\FF_m}(H)\cong \Oo_{\FF_m}(a,b)$. We set $d:=b-am\ge 1$. Recall that
\begin{equation}\label{pushforward}
\pi_*\Oo_{\FF_m}(x,y) =\bigoplus_{i=0}^{x}\Oo_{\PP^1}(y-im)
\end{equation}
for $x\ge 0$, and every line bundle $\Oo_{\FF_m}(-1,y)$ is acyclic. We define two toric line bundles
\begin{equation}\label{AB-F}
\Aa_m:=\Oo_{\FF_m}\bigl(a-1, m(a-1)-1 \bigr), \quad 
\Bb_m:=\Oo_{\FF_m}\bigl(a-2, m(a-1)+d-1\bigr).
\end{equation}

\begin{proposition}\label{H-AB-acm}
The line bundles $\Aa_m$ and $\Bb_m$ are $(a,b)$-aCM.
\end{proposition}

\begin{proof}
For $t\geq0$, we have
\[
\mathrm{H}^1\left(\Aa_m (ta,tb)\right)\cong\bigoplus_{i=0}^{a(t+1)-1} \mathrm{H}^1\left(\Oo_{\PP^1}(tb+m(a-1)-1-im)\right)\cong 0,
\]
because the smallest degree in the sum is
\[
tb+m(a-1)-1-m\bigl(a(t+1)-1\bigr)=td-1\geq-1.
\]
For $t=-1$, the line bundle $\Aa_m(-a,-b)\cong \Oo_{\FF_m}(-1,m(a-1)-b-1)$ is acyclic. If $t=-s-2$ with $s\geq0$, then by Serre duality we have
\begin{align*}
\mathrm{H}^1\left(\Aa_m (ta,tb)\right)&\cong \mathrm{H}^1\left(\Oo_{\FF_m}(a(s+1)-1, b(s+2)-am-1)\right)^\vee \\
&\cong \bigoplus_{i=0}^{a(s+1)-1} \mathrm{H}^1\left(\Oo_{\PP^1}(b(s+2)-am-1-im)\right)^\vee \cong 0,
\end{align*}
because the smallest degree in the sum is $d(s+2)+m-1 \ge -1$. This proves the assertion for $\Aa_m$. The same argument proves it for $\Bb_m$. 
\end{proof}

\begin{proposition}\label{H-Ext}
The line bundles $\Aa_m$ and $\Bb_m$ satisfy
\[
\Hom_{\FF_m}(\Aa_m,\Bb_m)=\Hom_{\FF_m}(\Bb_m,\Aa_m)=0,
\qquad
\Ext_{\FF_m}^1(\Aa_m,\Bb_m)=0,
\]
and
\[
\Ext_{\FF_m}^1(\Bb_m,\Aa_m)\cong \mathrm{H}^1\bigl(\Oo_{\FF_m}(1,-d)\bigr)\cong \mathrm{H}^1\bigl(\Oo_{\PP^1}(-d)\bigr)\oplus\mathrm{H}^1\bigl(\Oo_{\PP^1}(-d-m)\bigr)
\]
with $N:=\dim_{\CC}\Ext_{\FF_m}^1(\Bb_m,\Aa_m)=2d+m-2$. 
\end{proposition}

\begin{proof}
Note that $\Aa_m^{-1}\otimes\Bb_m=\Oo_{\FF_m}(-1,d)$ and so it is acyclic, and hence $\Ext_{\FF_m}^i(\Aa_m, \Bb_m)=0$ for $i=0,1$. The other assertions follow from 
\[
\pi_*\Oo_{\FF_m}(1,-d)=\Oo_{\PP^1}(-d) \oplus\Oo_{\PP^1}(-d-m). \qedhere
\]
\end{proof}

After toric linearizations have been chosen, the extension space in Proposition~\ref{H-Ext} is a direct sum of $N$ pairwise distinct one-dimensional character spaces
\begin{equation}
\Ext_{\FF_m}^1(\Bb_m,\Aa_m)=\bigoplus_{\chi\in W}\CC_{\chi}
\end{equation}
where $W\subset M$ is its set of weights. Since $\Aa_m$ and $\Bb_m$
are line bundles, they are simple. Proposition~\ref{H-Ext} therefore
shows that $(\Aa_m,\Bb_m)$ satisfies the hypotheses of
Theorem~\ref{general-covering}. Let
\[
\widetilde K_W:=\widetilde K(\Aa_m,\Bb_m)
\]
be its extension-weight covering quiver. Its vertices are
\[
Q_0=\left\{A_\chi~\mid~\chi\in M\right\} ~\amalg ~\left\{B_\psi~\mid~\psi\in M\right \}
\]
and it has one arrow $B_\psi\rightarrow A_\chi$ precisely when
$\psi-\chi\in W$.

\begin{proposition}\label{existence-finite-quiver}
If $N\ge 3$, then the quiver $\widetilde{K}_W$ contains a finite connected full subquiver $\Gamma=(\Gamma_0, \Gamma_1)$, that is, a finite full patch, with 
\[
\#\Gamma_1-\#\Gamma_0\ge 2.
\]
For the dimension vector $\alpha=(1, \dots, 1)$ with all ones, a representation $R$ in which every arrow is nonzero is Schur and satisfies
\[
\dim_{\CC}\Ext_\Gamma^1(R,R)=1-q_{\Gamma}(\alpha)=1+\#\Gamma_1-\#\Gamma_0\ge 3.
\]
Such subquivers may be chosen with arbitrarily large first Betti number.
\end{proposition}

\begin{proof}
Choose three distinct weights $\chi_0,\chi_1,\chi_2\in W$ and set
\[
u:=\chi_0-\chi_1,\qquad v:=\chi_0-\chi_2.
\]
For each $\lambda\in M$, we relabel the $A$-vertex by $A'_\lambda:=A_{\lambda-\chi_0}$. Since an arrow $B_\xi\rightarrow  A_\gamma$ exists precisely when $\xi-\gamma\in W$, the three selected weights give the arrows
\[
B_\xi\to A_{\xi-\chi_0}=A'_\xi, B_\xi\to A_{\xi-\chi_1} =A'_{\xi+u}, \qquad B_\xi\to A_{\xi-\chi_2} =A'_{\xi+v}.
\]
After suppressing the prime from the notation, these arrows become
\begin{equation}\label{three-arrows}
B_\xi\to A_\xi,\qquad B_\xi\to A_{\xi+u},\qquad B_\xi\to A_{\xi+v}.
\end{equation}
The subgroup $L=\ZZ u+\ZZ v\subset M$ has rank one or two. Fix a character $\eta\in M$ and consider the coset $\eta+L=\{\eta+au+bv\mid a,b\in\ZZ\}$. Then one can define a subquiver $\widetilde{K}_{\eta}\subset \widetilde{K}_W$ with vertices
\[
\left\{B_{\eta+\ell}, ~A_{\eta+\ell}~\mid~\ell\in L\right\}
\]
and the arrows \eqref{three-arrows}. The underlying undirected graph of $\widetilde{K}_\eta$ is connected.

Now choose a finite connected vertex set $S$ in $\widetilde{K}_{\eta}$ and let $\Gamma$ be the \emph{full} subquiver of $\widetilde{K}_W$ on $S$, i.e. $\Gamma$ contains every arrow of the original covering quiver $\widetilde{K}_W$, whose two endpoints lie in $S$. Passing from the selected subquiver of $\widetilde K_\eta$ to the full subquiver $\Gamma$ keeps the same vertices and can only add arrows. Since a finite connected graph satisfies
\[
\beta_1=\#(\text{edges})-\#(\text{vertices})+1,
\]
these additional arrows cannot decrease its first Betti number. 

\begin{claim}\label{three-cycles}
There exist finite connected full subquivers $\Gamma_N$ whose numbers of independent cycles $\beta_1(\Gamma_N)$ are unbounded. In particular, one can choose such a subquiver $\Gamma$ with at least three independent cycles.
\end{claim}
\begin{claimproof}
Suppose first that $\mathrm{rank}(L)=2$. The three weights produce the explicit hexagon
\[
\mathrm{H}_0 : \quad B_0\rightarrow A_u\leftarrow B_u \rightarrow A_{u+v}\leftarrow B_v\rightarrow A_v \leftarrow B_0
\]
as shown in Figure \ref{H-rank-two}. Its consecutive edges have weight differences $u,0,v,u,0,v$, with the appropriate signs when the edge is traversed against its arrow. 

\begin{figure}[ht]
\centering
\begin{tikzpicture}[
 vertex/.style={circle,fill=black,inner sep=1.7pt},
 >=Stealth
]
\node[vertex,label=left:$B_0$]        (B0)  at (-2,0) {};
\node[vertex,label=above left:$A_u$]  (Au)  at (-1,1.2) {};
\node[vertex,label=above right:$B_u$] (Bu)  at (1,1.2) {};
\node[vertex,label=right:$A_{u+v}$]   (Auv) at (2,0) {};
\node[vertex,label=below right:$B_v$] (Bv)  at (1,-1.2) {};
\node[vertex,label=below left:$A_v$]  (Av)  at (-1,-1.2) {};
\draw[->] (B0) -- (Au);
\draw[->] (Bu) -- (Au);
\draw[->] (Bu) -- (Auv);
\draw[->] (Bv) -- (Auv);
\draw[->] (Bv) -- (Av);
\draw[->] (B0) -- (Av);
\end{tikzpicture}
\caption{The hexagon $\mathrm{H}_0$ in $\widetilde K_\eta$.}
\label{H-rank-two}
\end{figure}
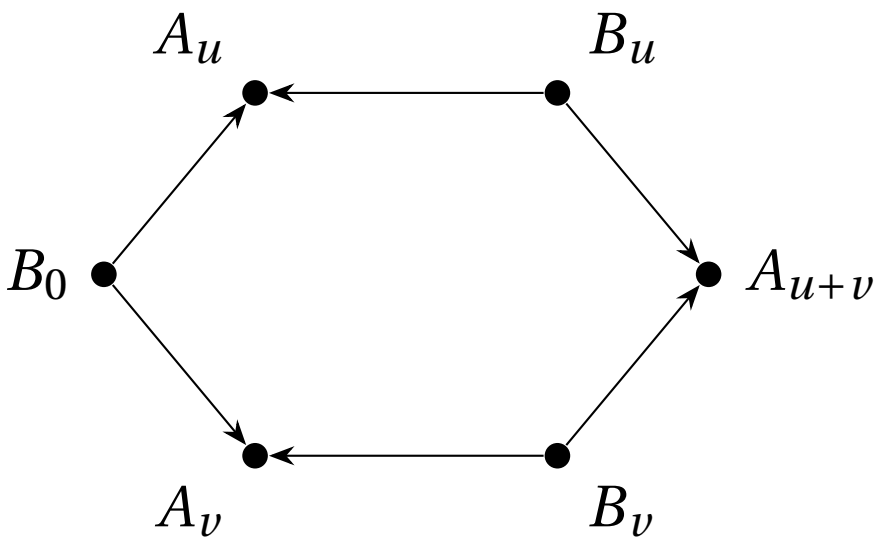
For every $\ell\in L$, one can translate the preceding hexagon by adding $\ell$ to every character index, producing another hexagon
\begin{equation}\label{H-translate-hexagon}
\mathrm{H}_\ell:\quad B_\ell\rightarrow A_{\ell+u}\leftarrow B_{\ell+u}\rightarrow A_{\ell+u+v}\leftarrow B_{\ell+v}\rightarrow A_{\ell+v}\leftarrow B_\ell.
\end{equation}
Since every $\ell\in L$ is of the form $iu+jv$, such hexagons are the doubly indexed family
\[
\left\{\mathrm{H}_{iu+jv}\mid(i,j)\in\ZZ^2\right\}.
\]
Figure~\ref{H-infinite-hexagons} shows this translation pattern schematically; the dots indicate that it continues
indefinitely in both lattice directions.

\begin{figure}[ht]
\centering
\begin{tikzpicture}[
 hex/.style={draw,thick},
 >=Stealth,
 scale=.78
]
\newcommand{\smallhex}[3]{%
 \draw[hex]
  (#1-1,#2) -- (#1-.5,#2+.72) -- (#1+.5,#2+.72) --
  (#1+1,#2) -- (#1+.5,#2-.72) -- (#1-.5,#2-.72) -- cycle;
 \node at (#1,#2) {$#3$};
}
\smallhex{-1.5}{.72}{\mathrm{H}_{-u+v}}
\smallhex{0}{1.44}{\mathrm{H}_v}
\smallhex{1.5}{2.16}{\mathrm{H}_{u+v}}
\smallhex{-1.5}{-.72}{\mathrm{H}_{-u}}
\smallhex{0}{0}{\mathrm{H}_0}
\smallhex{1.5}{.72}{\mathrm{H}_u}
\smallhex{-1.5}{-2.16}{\mathrm{H}_{-u-v}}
\smallhex{0}{-1.44}{\mathrm{H}_{-v}}
\smallhex{1.5}{-.72}{\mathrm{H}_{u-v}}
\node at (-3.4,-.72) {$\cdots$};
\node at (3.4,.72) {$\cdots$};
\node at (0,3.0) {$\vdots$};
\node at (0,-3.0) {$\vdots$};
\end{tikzpicture}
\caption{Translation tiles $H_{iu+jv}$ for all $(i,j)\in\ZZ^2$.}
\label{H-infinite-hexagons}
\end{figure}
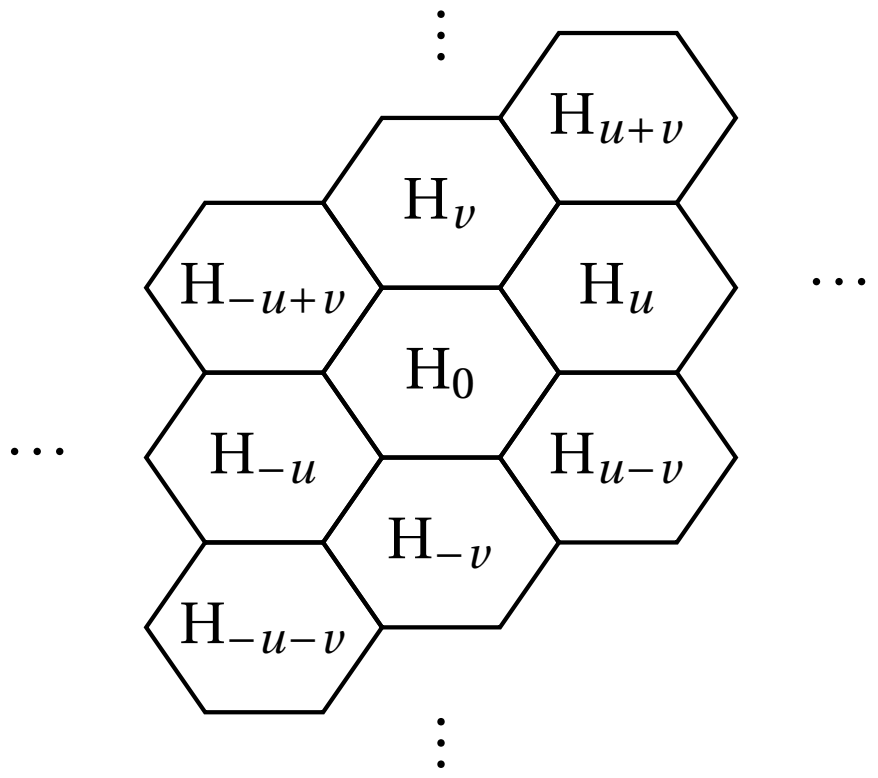
\noindent For simplicity, write
\[
B_{i,j}:=B_{iu+jv},\qquad A_{i,j}:=A_{iu+jv}.
\]
Then the arrows in $\widetilde{K}_{\eta}$ are
\[
B_{i,j}\to A_{i,j},\qquad B_{i,j}\to A_{i+1,j},\qquad B_{i,j}\to A_{i,j+1}.
\]
For $N\geq1$, take all $B_{i,j}$ with $0\leq i,j\leq N-1$ and all $A$-vertices occurring as endpoints of these arrows. The latter are the $A_{i,j}$ with $0\leq i,j\leq N$, except for $A_{N,N}$. Let $\Gamma_N^{\mathrm{sk}}$ denote the finite patch consisting of
these vertices and the arrows corresponding to the three selected
weights. Then it has
\[
\#B=N^2, \qquad \#A=(N+1)^2-1=N^2+2N,
\]
and each selected $B$-vertex contributes its three arrows. Consequently,
\[
\#\left(\Gamma_N^{\mathrm{sk}}\right)_0=2N^2+2N,
\qquad
\#\left(\Gamma_N^{\mathrm{sk}}\right)_1=3N^2.
\]
Since $\Gamma_N^{\mathrm{sk}}$ is connected, its cycle-space dimension is
\[
\beta_1\left(\Gamma_N^{\mathrm{sk}}\right)=\#\left(\Gamma_N^{\mathrm{sk}}\right)_1-\#\left(\Gamma_N^{\mathrm{sk}}\right)_0+1=(N-1)^2.
\]
In particular, the number of independent cycles in $\Gamma_N^{\mathrm{sk}}$ tends to infinity with $N$. Let $\Gamma_N$ be the full patch of $\widetilde K_W$ on the same vertex set as $\Gamma_N^{\mathrm{sk}}$. Since passing to the full patch can only add arrows,
\[
\beta_1(\Gamma_N)\geq \beta_1(\Gamma_N^{\mathrm{sk}})=(N-1)^2.
\] 

Suppose now that $\mathrm{rank}(L)=1$. We may relabel the three weights $\chi_0, \chi_1, \chi_2$ so that $\chi_0$ is extremal. Thus one can choose a generator $\rho$ of $L$ so that 
\[
u=r\rho,\qquad v=s\rho, \qquad \text{with }~ 0<r<s.
\]
Because $\rho$ generates $L=\ZZ u+\ZZ v$, one has $\gcd(r,s)=1$. Write
\[
A_i:=A_{\eta+i\rho},\qquad B_i:=B_{\eta+i\rho}.
\]
Then the three arrows in $\widetilde{K}_{\eta}$ are given by  
\begin{equation}\label{H-three-arrows}
B_i\to  A_i, \qquad B_i\to A_{i+r}, \qquad B_i\to A_{i+s},
\end{equation}
for each $i\in \ZZ$. The underlying graph induced by the vertices $\left\{A_i, B_i\mid i\in \ZZ\right\}$ is connected. Indeed,
\[
B_i\rightarrow A_{i+r}\leftarrow B_{i+r} \quad\text{and}\quad B_i\rightarrow A_{i+s}\leftarrow B_{i+s}
\]
allow moves by $r$ and $s$ along the index line, and connectivity therefore follows from $ar+bs=1$ for some $a,b\in \ZZ$. The equality $su=sr\rho=rs\rho=rv$ also gives two different finite walks with the same endpoints: one uses $s$ moves of size $u$, and the other uses $r$ moves of size $v$. Their union is a closed walk and hence contains an undirected cycle. Translations of this cycle along $L$ produce a one-dimensional ladder of cycles. The following calculation for a family of finite patches shows directly that their first Betti numbers are unbounded. Figure~\ref{H-rank1} depicts a simple case with $(u,v)=(\rho, 2\rho)$. Then each $B_i$ is joined to $A_i$, $A_{i+1}$, and $A_{i+2}$. The four vertices
\[
B_i,\qquad A_{i+1},\qquad B_{i+1},\qquad A_{i+2}
\]
already form an undirected cycle, and consecutive translates give the ladder-like chain shown below. For general $u=r\rho$ and $v=s\rho$ the corresponding elementary cycle may be longer, but the relation $su=rv$ plays the same role.

\begin{figure}[ht]
\centering
\begin{tikzpicture}[
 vertex/.style={circle,fill=black,inner sep=1.7pt},
 >=Stealth,
 x=1.25cm,
 y=1.25cm
]
\foreach \i in {0,...,5} {
  \node[vertex,label=above:$A_{\i}$] (A\i) at (\i,1) {};
}
\foreach \i in {0,...,3} {
  \node[vertex,label=below:$B_{\i}$] (B\i) at (\i+1,0) {};
}
\foreach \i in {0,...,3} {
  \pgfmathtruncatemacro{\j}{\i+1}
  \pgfmathtruncatemacro{\k}{\i+2}
  \draw[->] (B\i) -- (A\i);
  \draw[->] (B\i) -- (A\j);
  \draw[->] (B\i) -- (A\k);
}
\end{tikzpicture}
\caption{The skeleton of a finite rank-one patch for
$u=\rho$ and $v=2\rho$.}
\label{H-rank1}
\end{figure}
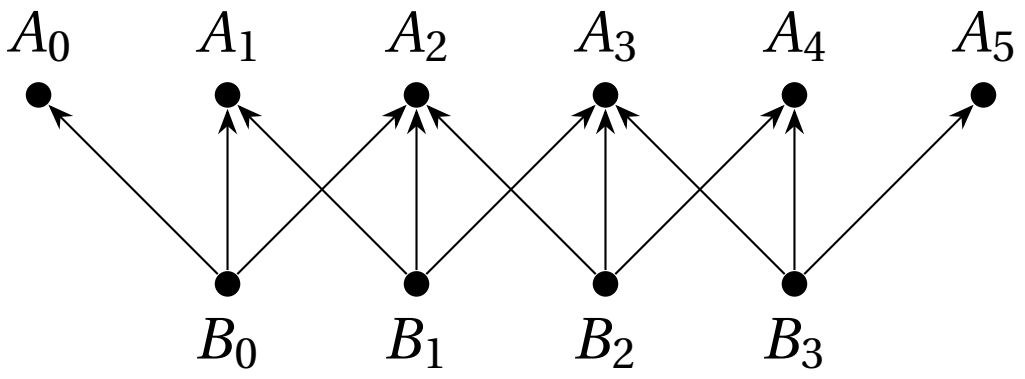
\noindent For $N\geq s$, consider $\{B_0,B_1,\ldots,B_{N-1}\}$ together with every $A$-vertex occurring as the endpoint of one of the three arrows in~\eqref{H-three-arrows}. Then the set of $A$-indices is
\[
\{0,\ldots,N-1\}\cup\{r,\ldots,N-1+r\}\cup\{s,\ldots,N-1+s\}= \{0,1,\ldots,N-1+s\}.
\]
Let $\Delta_N^{\mathrm{sk}}$ be the finite patch consisting of these vertices and the arrows in \eqref{H-three-arrows}. Then we have 
\[
\#\left(\Delta_N^{\mathrm{sk}}\right)_0=N+(N+s)=2N+s, \qquad  \#\left(\Delta_N^{\mathrm{sk}}\right)_1=3N.
\]
Consequently, we have
\[
\beta_1\left(\Delta_N^{\mathrm{sk}}\right)=\#\left(\Delta_N^{\mathrm{sk}}\right)_1-\#\left(\Delta_N^{\mathrm{sk}}\right)_0+1=N-s+1,
\]
which tends to infinity as $N\rightarrow \infty$. Let $\Delta_N$ be the full patch of $\widetilde K_W$ on the same vertex set. Since the additional weights can only add arrows,
\[
\beta_1(\Delta_N)\geq \beta_1(\Delta_N^{\mathrm{sk}})=N-s+1. \qedhere
\]
\end{claimproof}

\noindent For a finite connected graph, its first Betti number is
\[
 \beta_1(\Gamma)=\#\Gamma_1-\#\Gamma_0+1.
\]
Thus our choice for $\Gamma=\Gamma_N$ satisfies
\[
\#\Gamma_1-\#\Gamma_0+1\geq3,\qquad\text{or}\qquad\#\Gamma_1-\#\Gamma_0\geq2.
\]
Thus $\widetilde K_W$ contains finite full patches with arbitrarily large first Betti number. Let $\alpha=(1, \dots, 1)$ be the dimension vector with all-ones on $\Gamma$. Then $\Rep(\Gamma,\alpha)\cong\AA^{\#\Gamma_1}$. Choose $R$ in the open subset $U_{\Gamma}:=(\CC^\times)^{\#\Gamma_1}$ on which every arrow scalar is nonzero. As in the proof of Proposition \ref{ten-vertex}, $\End_\Gamma(R)=\CC$, so $R$ is Schur. Since every arrow of $\Gamma$ goes from a $B$-vertex to an $A$-vertex, $\Gamma$ is acyclic and therefore hereditary. The Euler-form identity gives
\[
\dim_{\CC}\Ext^1_\Gamma(R,R)=\dim_\CC \End_\Gamma(R)-q_\Gamma(\alpha)=1-\bigl(\#\Gamma_0-\#\Gamma_1\bigr)\geq 3.
\]
In particular,
\[
 q_\Gamma(\alpha)=\#\Gamma_0-\#\Gamma_1\leq-2. \qedhere
\]
\end{proof}

\begin{theorem}\label{H-wild}
The polarized toric surface $\bigl(\FF_m, \Oo_{\FF_m}(a,b)\bigr)$ is toric-wild for $m+2d \ge 5$. 
\end{theorem}

\begin{proof}
Note that the quiver $\Gamma$ in Proposition \ref{existence-finite-quiver} is connected and acyclic, because it has no directed cycles. By the classification of connected acyclic quivers in \cite{ASS}, a connected acyclic quiver is of finite type precisely when its underlying graph is Dynkin, of tame type precisely when it is extended Dynkin, and otherwise is wild. The negativity $q_{\Gamma}(\alpha)\le -2$ excludes the Dynkin and extended Dynkin cases. Hence $\Gamma$ is a wild hereditary quiver; equivalently, its representation category admits an exact representation embedding
\[
\mathbf{mod} \CC\langle x,y\rangle\longrightarrow\Rep(\Gamma).
\]
By Theorem~\ref{general-covering}, restriction to $\Gamma$ gives an
exact fully faithful functor
\[
\left(\Phi_{\Aa_m,\Bb_m}\right)_{|{\Rep(\Gamma)}}:\Rep(\Gamma)
\longrightarrow\aCM_T\bigl(\FF_m,\Oo_{\FF_m}(a,b)\bigr).
\]
It preserves indecomposable and Schur objects, reflects isomorphisms,
and induces injections on first extension groups. Composing it with the
preceding representation embedding proves equivariant wildness.

It remains to check the equivalence relation used for toric representation type, which can be obtained by the same argument used at the end of the proof of Theorem \ref{toric-wild-Q}. Indeed, fixing the dimension vector fixes
\[
r=\mathrm{rank}(\Ee_R)=\sum_{\chi\in M}\dim R(A_{\chi}) +\sum_{\psi\in M}\dim R(B_{\psi})
\]
and
\[
c_1(\Ee_R)=\Bigl(\sum_{\chi\in M}\dim R(A_{\chi})\Bigr)c_1(\Aa_m) +\Bigl(\sum_{\psi\in M}\dim R(B_{\psi})\Bigr)c_1(\Bb_m).
\]
If two such bundles with the same dimension vector are isomorphic after a twist by $\Oo_{\FF_m}(t\!a,t\!b)$, comparison of the first Chern classes gives $\Oo_{\FF_m}(r\!t\!a,r\!t\!b)\cong \Oo_{\FF_m}$ in $\Pic(\FF_m)$, and this forces $t=0$. A character twist translates every vertex in the finite support by one common element $\eta\in M$. A nonempty finite subset of the torsion-free lattice $M$ cannot be invariant under a nonzero translation: otherwise iteration would produce infinitely many support vertices. After fixing one support vertex as the origin, we therefore have $\eta=0$. Hence neither polarization twists nor character twists identify distinct members of the constructed families.
\end{proof}

\begin{remark}
The quiver $\Gamma$ used in Theorem \ref{H-wild} also gives the geometric toric-wildness directly. The base-change group for $\alpha$ is 
\[
G_{\alpha}=\prod_{z\in \Gamma_0}\operatorname{GL}_{\alpha_z}(\CC)=(\CC^{\times})^{\#\Gamma_0}
\]
and its diagonal subgroup $\Delta\cong \CC^{\times}$ acts trivially. Thus the effective base-change group $\PP G_{\alpha}$ has dimension
$\#\Gamma_0-1$. On $U_{\Gamma}$ the stabilizer modulo $\Delta$ is trivial, so we have 
\[
\dim(U_\Gamma/\PP G_\alpha)= \#\Gamma_1-(\#\Gamma_0-1)=\beta_1(\Gamma).
\]
Since $\beta_1(\Gamma)$ can be arbitrarily large, the quivers $\Gamma=\Gamma_N$ yield Schur families of arbitrarily large dimension.
\end{remark}

\begin{remark}\label{except}
The numerical pairs not covered by Theorem~\ref{H-wild} are
\[
(m,d)\in \left\{ (0,1),(0,2),(1,1),(2,1)\right\}.
\]
For $m=0$, one is back on $Q=\PP^1\times\PP^1$. Theorem \ref{H-wild} shows that the polarized surface $\bigl( Q, \Oo_Q(1,b)\bigr)$ is toric-wild for $b\ge 3$; hence all cases with $m=0$ are settled. For $(m,d)=(1,1)$ and $(2,1)$, the pair $(\Aa_m,\Bb_m)$ has respectively only one and two extension-weights so that the strategy in the proof of Theorem \ref{H-wild} is not applicable. In particular, the two types of polarized Hirzebruch surfaces
\[
\bigl(\FF_1, \Oo_{\FF_1}(a,a+1) \bigr),\quad \bigl(\FF_2, \Oo_{\FF_2}(a,2a+1) \bigr)
\]
with $a\geq 1$, require separate treatment.
\end{remark}

\begin{proposition}\label{T-tame-finite}
The rational normal scroll $\bigl( \FF_1, \Oo_{\FF_1}(1,2)\bigr)$ of degree $3$ is toric-finite, and the rational normal scroll $\bigl(\FF_2, \Oo_{\FF_2}(1,3) \bigr)$ of degree $4$, is toric-countable. 
\end{proposition}

\begin{proof}
Since $\bigl( \FF_1, \Oo_{\FF_1}(1,2)\bigr)$ is of finite type in the usual sense by \cite[Theorem, pp.~347--348]{EH88}, it is automatically toric-finite. Indeed, the indecomposable toric $(1,2)$-aCM bundles are
\[
\Oo_{\FF_1}, \quad \Oo_{\FF_1}(0,1), \quad \Oo_{\FF_1} (0,2), \quad \Oo_{\FF_1}(1,1),
\]
and the syzygy bundle $\Ee$ of rank two, defined by
\[
0\to \Ee \to \Oo_{\FF_1}(1,2)^{\oplus3} \to \Oo_{\FF_1}(2,3) \to 0.
\] 
For $\bigl( \FF_2, \Oo_{\FF_2}(1,3)\bigr)$, it is known from \cite[Theorem 3.2]{FM17} that any indecomposable toric $(1,3)$-aCM bundle $\Ee$ on $\FF_2$ fits into an exact sequence
\[
0\to \Oo_{\FF_2}(0,-1)^{\oplus a}\to \Ee \to \Oo_{\FF_2}(-1,0)^{\oplus b} \to 0,
\]
for $|a-b|\le 1$, except for finitely many vector bundles whose ranks are at most two. By the same argument as in the proof of Proposition \ref{pol-(1,2)} one can show that there exist exactly two indecomposable toric $(1,3)$-aCM bundles of rank $r=a+b\ge 3$. Note that the line bundles $\Oo_{\FF_2}(0,-1)$ and $\Oo_{\FF_2}(-1,0)$ correspond to $\Aa$ and $\Bb$, respectively with $(a,b)=(1,1)$. 
\end{proof}


\section{Boundary cases for surfaces}\label{another}
In this section, we use a Koszul-Steiner construction on Hirzebruch surfaces. Set $\Ll_m:=\Oo_{\FF_m}(0,-1)$ and $\Mm_m:=\Oo_{\FF_m}(1, 2m-1)$. Then for $\Nn_m:=\Mm_m\otimes \Ll_m^{-1}=\Oo_{\FF_m}(1,2m)$ one has 
\[
\mathrm{H}^0(\Nn_m) =\bigoplus_{\chi\in M}\mathrm{H}^0(\Nn_m)_\chi,\qquad 
\mathfrak{n}_m:=\mathrm{h}^0(\Nn_m)=3m+2,
\]
and every nonzero character space occurring here is one-dimensional. Choosing a nonzero section in each character space gives a monomial basis. More concretely, choose homogeneous coordinates $[x_0:x_1]$ on the base $\PP^1$ and toric fibre coordinates $y_0,y_1$ compatible with $\pi_*\Nn_m \cong\Oo_{\PP^1}(2m)\oplus\Oo_{\PP^1}(m)$. We may take
\[
\begin{cases}
~~z_{0\!j}:=y_0x_0^{2m-j}x_1^j  &\text{for }0\leq j\leq2m;\\
~~z_{1\!j}:=y_1x_0^{m-j}x_1^j &\text{for }0\leq j\leq m.
\end{cases}
\]
These $3m+2$ sections form a basis of $\mathrm{H}^0(\Nn_m)$. After translating all characters by a common character and choosing a basis $u,v$ of the character lattice, their weights are
\begin{equation}\label{Fm-monomial-weights}
\mathrm{wt}(z_{0\!j})=j\!v, \qquad \mathrm{wt}(z_{1\!j})=u+j\!v.
\end{equation}
Thus the basis is indexed by the lattice points
\begin{equation}\label{Fm-KS-polytope}
\Lambda_m= \{(0,j) \mid 0\leq j\leq2m\} \sqcup  \{(1,j)\mid 0\leq j\leq m\}.
\end{equation}
For example, when $m=2$, the eight monomial sections are
\[
\big\{y_0x_0^4, y_0x_0^3x_1,y_0x_0^2x_1^2, y_0x_0x_1^3,y_0x_1^4\big\} ~\sqcup~ \big\{ y_1x_0^2,y_1x_0x_1,y_1x_1^2\big\},
\]
whose respective weights are $\{0,v,2v,3v,4v,u,u+v,u+2v\}$. When $a\geq4$, both $\Ll_m$ and $\Mm_m$ are $(a,b)$-aCM, as can be checked directly using the pushforward formula and Serre duality. Moreover, $\mathrm{H}^q(\Nn_m)=0$ for $q>0$, while $\Nn_m^{-1}$ is acyclic. Thus $(\Ll_m,\Mm_m)$ is a strong exceptional pair, whose Kronecker block has $\mathfrak{n}_m=3m+2$ arrows.

\begin{proposition}\label{Fm-KS-seed}
For $m\ge 1$, $a\ge 4$, and $d:=b-ma\ge 1$, put $\kappa:=u+mv$ and identify $\Lambda_m$ with its character set via~\eqref{Fm-monomial-weights}. There is a $T$-equivariant exact sequence
\begin{equation}\label{Fm-KS-resolution}
\begin{gathered}
\mathcal V_m:=
\left(\bigoplus_{\lambda\in\Lambda_m\setminus\{0\}}(\Mm_m)_{-\lambda}\right)
\oplus
\left(\bigoplus_{\lambda\in\Lambda_m\setminus\{\kappa\}}(\Mm_m)_{\kappa-\lambda}\right)
\oplus(\Mm_m)_0,\\
0\to(\Ll_m)_0\oplus(\Ll_m)_\kappa
\to\mathcal V_m\to\Gg_m\to0.
\end{gathered}
\end{equation}
where $\Gg_{m}$ is an $(a,b)$-aCM Schur toric bundle of rank $6m+1$ such that 
\[
\dim_\CC \Ext^1_{\FF_m}(\Gg_{m},\Gg_{m})=6m,\qquad \Ext^q_{\FF_m}(\Gg_{m},\Gg_{m})\cong 0
\]
for $q\ge 2$. The associated Kronecker representation has dimension vector $(2,2\mathfrak{n}_m-1)$ as a representation of the Kronecker quiver $K_{\mathfrak{n}_m}$.
\end{proposition}

\begin{proof}
Take two copies of the $\mathfrak{n}_m$-arrow star and identify the leaf for $z_{00}$ in the first copy with the leaf for $z_{1m}$ in the second, as in Figure~\ref{Fm-overlapped}. A section of character $\lambda$ defines an equivariant map $(\Ll_m)_\alpha\to(\Mm_m)_\beta$ precisely when $\lambda+\beta-\alpha=0$. Thus the second source has character $\Delta:=\kappa=u+mv$; the first-star leaves have characters $-\lambda$, and the second-star leaves have characters $\kappa-\lambda$. The shared leaf has character $0$. Forgetting the character twists recovers the resolution 
\[
0\rightarrow \Ll_m^{\oplus2}\rightarrow \Mm_m^{\oplus(6m+3)}\rightarrow \Gg_m\to0.
\]

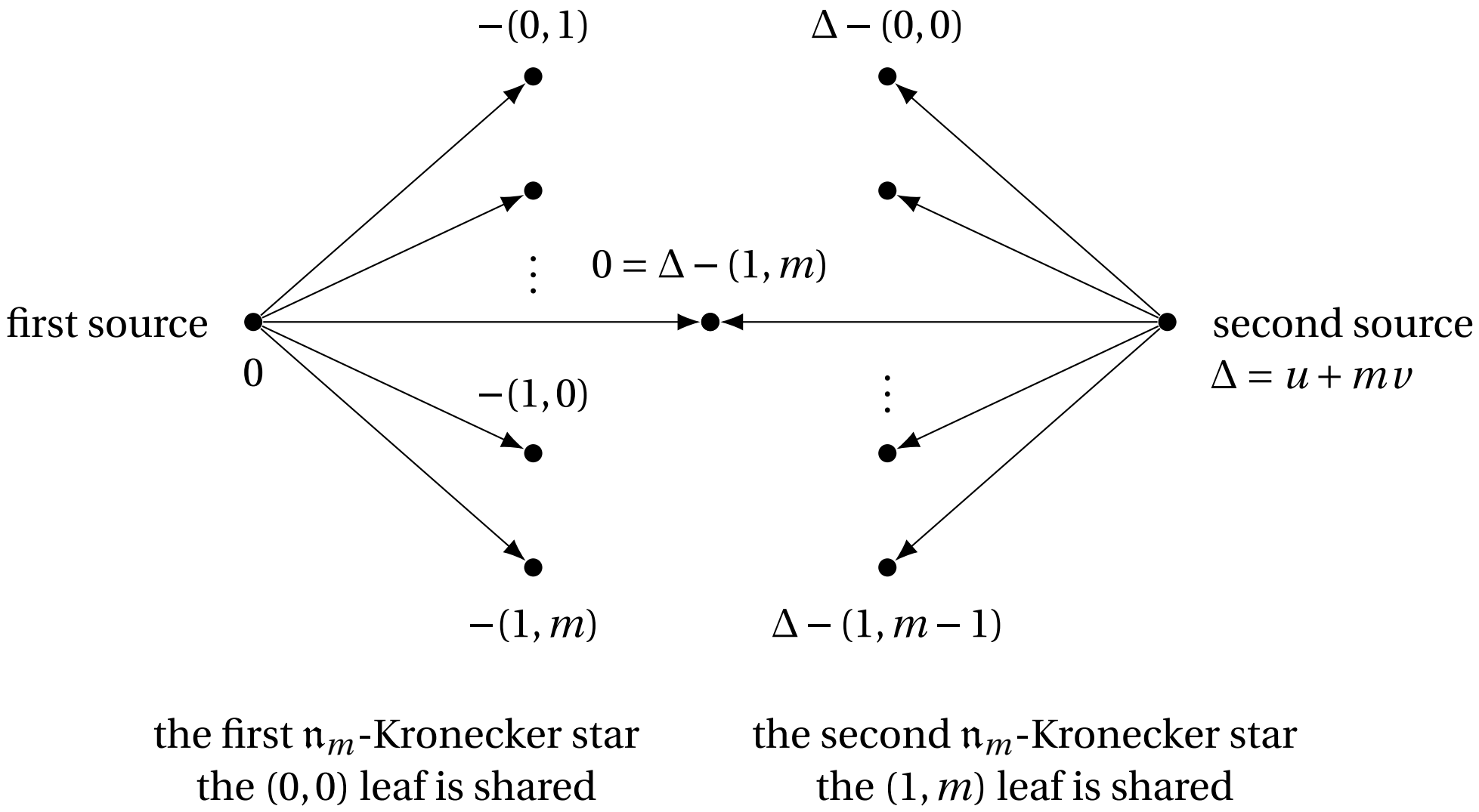
\begin{figure}[ht]
\centering
\begin{tikzpicture}[
  x=1cm,y=1cm,
  every node/.style={font=\small,text=black},
  vertex/.style={circle,fill=black,inner sep=1.6pt},
  arr/.style={black,-{Latex[length=2mm]},thin}
]
  \node[vertex] (S0) at (-4,0) {};
  \node[below=3pt of S0] {$0$};
  \node[left=5pt of S0] {first source};

  \node[vertex] (Sd) at (4,0) {};
  \node[below right=4pt and 5pt of Sd] {$\Delta=u+mv$};
  \node[right=5pt of Sd] {second source};

  \node[vertex] (Z) at (0,0) {};
  \node[vertex] (Z) at (0,0) {};
  \node[above=5pt of Z,fill=white,inner sep=2pt] {$0=\Delta-(1,m)$};

  \node[vertex] (L1) at (-1.55,2.15) {};
  \node[above=2pt of L1] {$-(0,1)$};
  \node[vertex] (L2) at (-1.55,1.15) {};
  \node[below=4pt of L2] {$\vdots$};
  \node[vertex] (L3) at (-1.55,-1.15) {};
  \node[above=4pt of L3] {$-(1,0)$};
  \node[vertex] (L4) at (-1.55,-2.15) {};
  \node[below=4pt of L4] {$-(1,m)$};

  \node[vertex] (R1) at (1.55,2.15) {};
  \node[above=2pt of R1] {$\Delta-(0,0)$};
  \node[vertex] (R2) at (1.55,1.15) {};
  \node[vertex] (R3) at (1.55,-1.15) {};
  \node[above=4pt of R3] {$\vdots$};
  \node[vertex] (R4) at (1.55,-2.15) {};
  \node[below=4pt of R4] {$\Delta-(1,m-1)$};

  \draw[arr] (S0) -- (Z);
  \draw[arr] (S0) -- (L1);
  \draw[arr] (S0) -- (L2);
  \draw[arr] (S0) -- (L3);
  \draw[arr] (S0) -- (L4);

  \draw[arr] (Sd) -- (Z);
  \draw[arr] (Sd) -- (R1);
  \draw[arr] (Sd) -- (R2);
  \draw[arr] (Sd) -- (R3);
  \draw[arr] (Sd) -- (R4);

  \node[align=center] at (-2.75,-3.85)
    {the first $\mathfrak{n}_m$-Kronecker star\\the $(0,0)$ leaf is shared};
  \node[align=center] at (2.75,-3.85)
    {the second $\mathfrak{n}_m$-Kronecker star\\the $(1,m)$ leaf is shared};
\end{tikzpicture}
\caption{Two $\mathfrak{n}_m$-Kronecker stars with one leaf identified.}
\label{Fm-overlapped}
\end{figure}

The map is explicitly given by
\[
(s,t)\longmapsto \left( \{s z_{ij}\}_{(i,j)\ne(0,0)}, \{t z_{ij}\}_{(i,j)\ne(1,m)}, s z_{00}+t z_{1m} \right).
\]
Suppose that $(s,t)$ lies in the kernel. Then all but at most one monomial in each star vanish, and the common column then forces the remaining monomials to vanish. This contradicts the basepoint-freeness of $\Nn_m$. Thus one obtains an exact sequence \eqref{Fm-KS-resolution} with a toric vector bundle $\Gg_m$ of rank $6m+1$. 

Now the long exact sequence of cohomology of \eqref{Fm-KS-resolution} twisted by $\Oo_{\FF_m}(at,bt)$ yields
\[
0\to \mathrm{H}^1(\Gg_m(a\!t,b\!t)) \rightarrow \mathrm{H}^2(\Oo_{\FF_m}(a\!t,b\!t-1))^{\oplus 2} \to \mathrm{H}^2(\Oo_{\FF_m}(a\!t+1, b\!t+2m-1))^{\oplus (2\mathfrak{n}_m-1)}.
\]
By Serre duality, the vanishing $\mathrm{H}^1(\Gg_m(at,bt))$ is equivalent to the surjectivity of the map 
\[
\mathrm{H}^0(\Oo_{\FF_m}(-a\!t-3, -b\!t-3m-1))^{\oplus (2\mathfrak{n}_m-1)} \longrightarrow \mathrm{H}^0(\Oo_{\FF_m}(-a\!t-2, -b\!t-m-1))^{\oplus 2},
\]
which is given by the two copies of the toric monomial multiplication map
\begin{equation}\label{mono-mult}
\mathrm{H}^0(\Oo_{\FF_m}(-a\!t-3, -b\!t-3m-1))\otimes \mathrm{H}^0(\Nn_m) \longrightarrow \mathrm{H}^0(\Oo_{\FF_m}(-a\!t-2, -b\!t-m-1)),
\end{equation}
with the corresponding identification to $(0,0)=(1,m)$. For $t\ge 0$, the surjectivity holds vacuously. If $t\le -1$, then the line bundle $\Oo_{\FF_m}(-a\!t-3, -b\!t-3m-1)$ is nef so that the monomial multiplication \eqref{mono-mult} is surjective. In a monomial basis $e_{i\!j}$ of $\mathrm{H}^0(\Oo_{\FF_m}(-a\!t-3, -b\!t-3m-1))$, the relevant monomial relations take the form
\[
e_{i\!j}z_{00}=e_{i,j-1}z_{01}\quad \text{for }j>0
\qquad \text{and} \qquad 
e_{i\!j}z_{00}=e_{i-1,j}z_{10}\quad \text{for }i>0,
\]
and the remaining corner coefficient is transferred between the two stars by
\[
e_{00}z_{1m}=e_{0m}z_{10}.
\]
Thus the map is surjective and so $\Gg_m$ is $(a,b)$-aCM.

Finally, the underlying graph $\Gamma$ is the union of two $\mathfrak{n}_m$-edge stars with one leaf identified, hence it is a tree. Let $U=\langle e_1,e_2\rangle$ be the two-dimensional source and denote the target vectors in the first and second stars by $x_\lambda$ and $y_\lambda$, respectively, with $x_{(0,0)}=y_{(1,m)}=:z$ for the common leaf. Apart from this identification, the vectors $x_\lambda$ and $y_\lambda$ form the chosen basis of the target $V$. For the arrow $\lambda$, its linear map satisfies
\[
A_\lambda(e_1)=x_\lambda, \qquad A_\lambda(e_2)=y_\lambda.
\]
Let $(P,Q)$ be an endomorphism of the Kronecker representation, so
that $QA_\lambda=A_\lambda P$ for every $\lambda$. Write
\[
P(e_1)=ae_1+ce_2, \qquad P(e_2)=be_1+de_2.
\]
Using the arrow $(0,0)$ (resp. $(1,m)$) and applying the commutativity relation to $e_1$ (resp. $e_2$), one obtains 
\[
Qz=az+c\,y_{(0,0)}=b\,x_{(1,m)}+dz.
\]
Therefore, we obtain $b=c=0$ and $a=d$; hence $P=a{\cdot}I_U$. The remaining relations $QA_\lambda=A_\lambda P$ then
give
\[
Qx_\lambda=ax_\lambda, \qquad Qy_\lambda=ay_\lambda
\]
for every $\lambda$. Since these vectors span $V$, one obtains $Q=a{\cdot}I_V$. Thus every endomorphism is scalar, so the associated $\mathfrak{n}_m$-Kronecker representation of dimension $(2,2\mathfrak{n}_m-1)$ is Schur. Its Tits form is
\[
q_{K_{\mathfrak{n}_m}}(2,2\mathfrak{n}_m-1)=5-2\mathfrak{n}_m=1-6m,
\]
and therefore
\begin{equation}\label{Fm-KS-ordinary-ext}
\dim_\CC \Ext^1_{\FF_m}(\Gg_{m},\Gg_{m})=1-q_{K_{\mathfrak{n}_m}}(2,2\mathfrak{n}_m-1)=6m \quad \text{and}  \quad \Ext^{q}_{\FF_m}(\Gg_{m},\Gg_{m})\cong 0
\end{equation}
for every $q\ge 2$. 
\end{proof}

\begin{proposition}\label{Fm-KS-extweights}
Let $\Gg=\Gg_{m}$ be the toric bundle in Proposition~\ref{Fm-KS-seed}. Then we have
\[
\End_T(\Gg)=\CC, \qquad \Ext_T^1(\Gg,\Gg)=0.
\]
We also have
\[
\Ext_{\FF_m}^1(\Gg,\Gg)=\bigoplus_{\chi\in W_m}\CC_\chi,
\]
with
\begin{equation}\label{Fm-KS-ext-support}
\begin{split}
W_m={}&\big\{u+kv\mid -m\leq k\leq m-1\big\}
\sqcup\big\{kv\mid1\leq k\leq m\big\}\\
&\qquad\sqcup\big\{kv\mid-2m\leq k\leq-1\big\}
\sqcup\big\{-u+kv\mid1-m\leq k\leq0\big\}.
\end{split}
\end{equation}
\end{proposition}

\begin{proof}
Let $R_{\Gg}=(U,V,(A_\lambda)_{\lambda\in\Lambda_m})$ be the homogeneous $\mathfrak{n}_m$-Kronecker representation corresponding to $\Gg$. For each character $\chi$, the weight-$\chi$ part of its deformation complex is
\begin{equation}\label{Fm-homogeneous-deformation}
C^0_\chi= \bigl(\End(U)\oplus\End(V)\bigr)_\chi \longrightarrow
C^1_\chi=\bigoplus_{\lambda\in\Lambda_m}
\left(\Hom(U,V)\otimes\CC_\lambda\right)_\chi,
\end{equation}
defined by $(P,Q)\mapsto (QA_\lambda-A_\lambda P)_{\lambda\in\Lambda_m}$.
The source characters are $0$ and $\kappa=u+mv$. The target characters are $-\lambda$ for $\lambda\in\Lambda_m\setminus\{0\}$, $\kappa-\lambda$ for $\lambda\in\Lambda_m\setminus\{\kappa\}$, and the common character $0$. Each arrow summand of the deformation complex includes the section character $\lambda$.

We now describe the differential in coordinates. Write $U=\langle e_1,e_2\rangle$, and let $v_a,v_b$ be target basis vectors. A homogeneous source-endomorphism coefficient $p_{ji}$ occurs in $C^0_\chi$ exactly when $\mathrm{wt}(e_j)-\mathrm{wt}(e_i)=\chi$, and a target-endomorphism coefficient $q_{ba}$ occurs exactly when $\mathrm{wt}(v_b)-\mathrm{wt}(v_a)=\chi$. A row of $C^1_\chi$ is indexed by a triple $(\lambda,b,i)$ satisfying
\[
\mathrm{wt}(v_b)-\mathrm{wt}(e_i)+\lambda=\chi;
\]
it records the $v_b$-coefficient of the deformation of $A_\lambda$ applied to $e_i$. Recalling $A_\lambda(e_1)=x_\lambda$ and $A_\lambda(e_2)=y_\lambda$, the two possible row formulas are
\begin{equation}\label{Fm-deformation-coord}
\begin{cases}
~~(QA_\lambda-A_\lambda P)_{b1}=q_{b,x_\lambda} -\delta_{b,x_\lambda}p_{11}-\delta_{b,y_\lambda}p_{21};\\ 
~~(QA_\lambda-A_\lambda P)_{b2}=q_{b,y_\lambda}-\delta_{b,x_\lambda}p_{12}-\delta_{b,y_\lambda}p_{22}.
\end{cases}
\end{equation}
Only the terms of total weight $\chi$ are retained.

Suppose that $x_\lambda$ is not the common leaf $z$. It is incident to only one coefficient arrow $e_1\to x_\lambda$. Hence a variable $q_{b,x_\lambda}$ in~\eqref{Fm-deformation-coord} occurs in exactly one row, with coefficient $1$. We use it as a pivot, solve that row for $q_{b,x_\lambda}$ and delete the corresponding row and column. This operation does not change the remaining kernel or cokernel. The same applies to $q_{b,y_\lambda}$ whenever $y_\lambda\ne z$. Iterating removes the two stars from their outer leaves toward the common leaf. Only variables involving
\[
z=x_{(0,0)}=y_{(1,m)}
\]
can occur in equations from both stars, so only the final step can couple the two eliminations.

In weight zero, the matrix left after these elementary eliminations is the incidence matrix
\[
\CC^{\Gamma_0}\longrightarrow\CC^{\Gamma_1},\qquad
(c_v)_v\longmapsto (c_{\operatorname{head}(a)}-c_{\operatorname{tail}(a)})_a
\]
of the coefficient tree $\Gamma$. 
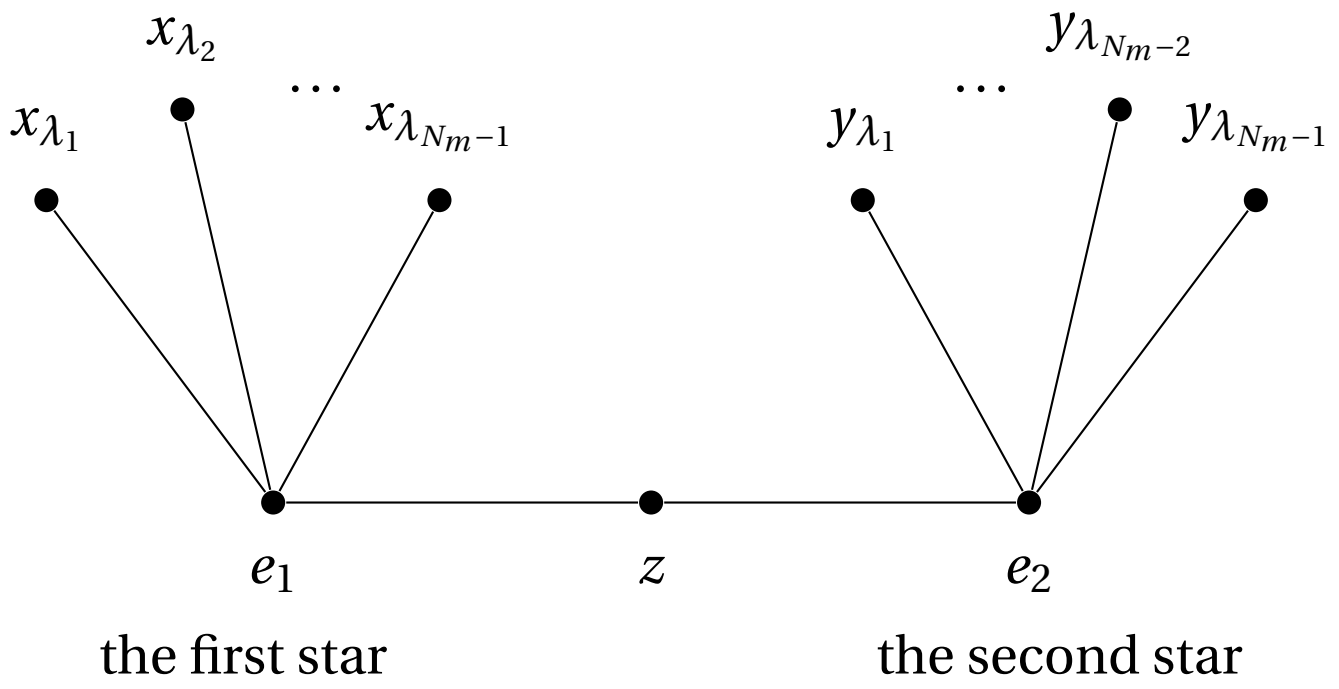
\begin{figure}[ht]
\centering
\begin{tikzpicture}[
  x=1cm,y=1cm,
  every node/.style={font=\small},
  vertex/.style={circle,fill=black,inner sep=1.6pt},
  edge/.style={thin}
]
  \node[vertex] (e1) at (-2.5,0) {};
  \node[below=4pt of e1] {$e_1$};

  \node[vertex] (e2) at (2.5,0) {};
  \node[below=4pt of e2] {$e_2$};

  \node[vertex] (z) at (0,0) {};
  \node[below=4pt of z] {$z$};

  \node[vertex] (x1) at (-4,2.0) {};
  \node[above=3pt of x1] {$x_{\lambda_1}$};

  \node[vertex] (x2) at (-3.1,2.6) {};
  \node[above=3pt of x2] {$x_{\lambda_2}$};

  \node at (-2.2,2.7) {$\cdots$};

  \node[vertex] (xr) at (-1.4,2.0) {};
  \node[above=3pt of xr] {$x_{\lambda_{N_m-1}}$};

  \node[vertex] (y1) at (1.4,2.0) {};
  \node[above=3pt of y1] {$y_{\lambda_1}$};

  \node at (2.2,2.7) {$\cdots$};

  \node[vertex] (y2) at (3.1,2.6) {};
  \node[above=3pt of y2] {$y_{\lambda_{N_m-2}}$};

  \node[vertex] (yr) at (4,2.0) {};
  \node[above=3pt of yr] {$y_{\lambda_{N_m-1}}$};

  \draw[edge] (e1) -- (x1);
  \draw[edge] (e1) -- (x2);
  \draw[edge] (e1) -- (xr);
  \draw[edge] (e1) -- (z);

  \draw[edge] (e2) -- (y1);
  \draw[edge] (e2) -- (y2);
  \draw[edge] (e2) -- (yr);
  \draw[edge] (e2) -- (z);

  \node[align=center] at (-2.7,-1.0)
    {the first star};

  \node[align=center] at (2.7,-1.0)
    {the second star};
\end{tikzpicture}

\caption{The coefficient graph $\Gamma$.}
\label{fig:coefficient-tree}
\end{figure}
Because $\Gamma$ is connected, its kernel consists of the constant functions, namely the diagonal scalar endomorphism. Since a tree satisfies $\#\Gamma_1=\#\Gamma_0-1$, the incidence matrix has full row rank and its cokernel is zero. Thus the weight-zero cohomology is
\[
\mathrm{H}^0(C^\bullet_0)=\CC, \qquad \mathrm{H}^1(C^\bullet_0)=0.
\]
Now let $\chi\ne0$. The homogeneous kernel contains no diagonal scalar. Leaf elimination either assigns a pivot to every row, giving $\mathrm{H}^1(C^\bullet_\chi)=0$, or leaves exactly one endpoint row without a compatible endomorphism variable. To locate the latter case, write the two rows of~\eqref{Fm-KS-polytope} as the integer intervals
\[
I_0=\{0,1,\ldots,2m\}, \qquad I_1=\{0,1,\ldots,m\},
\]
For the interval comparison, use auxiliary vertex labels obtained by negating all actual source and target characters, and put $\tau:=-\chi$. Then the source labels are $0,-u-mv$, the leaf labels are $\lambda$ and $\lambda-u-mv$, and the auxiliary row condition is $\widetilde{\mathrm{wt}}(v_b)-\widetilde{\mathrm{wt}}(e_i)-\lambda=\tau$. The section intervals have labels $jv$ and $u+jv$, respectively. Sweeping the pivots from both ends leaves one unmatched endpoint in precisely the following cases:
\[
\begin{array}{c|c|c}
\hline
\text{rows being compared}&\text{auxiliary weight }\tau&\text{number of weights}\\\hline\hline
I_1\text{ against }I_0&-u+kv,\ 1-m\leq k\leq m&2m\\
\text{left endpoints of }I_0&kv,\ -m\leq k\leq-1&m\\
\text{right endpoints of }I_0&kv,\ 1\leq k\leq2m&2m\\
I_0\text{ against }I_1&u+kv,\ 0\leq k\leq m-1&m\\\hline
\end{array}
\]
For example, $\tau=-u+kv$ translates the $u+I_1v$ interval to $(I_1+k)v$; the endpoint sweep leaves one row for $1-m\leq k\leq m$. The other cases are obtained by the same interval comparison. The actual deformation character is $\chi=-\tau$. Negating the four sets in the table and reindexing $k$ gives exactly~\eqref{Fm-KS-ext-support}. Each surviving row contributes a one-dimensional cokernel, giving $6m$ distinct nonzero weights.
\end{proof}

\begin{theorem}\label{Fm-KS-wild}
The polarized toric surface $\bigl(\FF_m,\Oo_{\FF_m}(a,b)\bigr)$ is toric-wild for any $m\ge 1$ and $a\ge 4$. 
\end{theorem}

\begin{proof}
Let $\Gg_m$ be the toric $(a,b)$-aCM bundle constructed in Proposition~\ref{Fm-KS-seed}. Consider the four character shifts
\[
S:=\left\{\eta_1=0,\quad\eta_2=u+v,\quad\eta_3=u,\quad\eta_4=u-v\right\},
\]
and set
\[
\Gg_{m,i}:=\Gg_m\otimes\CC_{\eta_i}, \qquad 1\leq i\leq4.
\]
By Proposition~\ref{Fm-KS-extweights} and our convention,
\[
\Ext_T^1(\Gg_{m,i},\Gg_{m,j})
\cong \Ext_{\FF_m}^1(\Gg_m,\Gg_m)_{\eta_i-\eta_j}.
\]
Thus an arrow $i\to j$ occurs precisely when
$\eta_i-\eta_j\in W_m$. For $m\geq2$, the full $\Ext_T^1$-quiver on these four shifts has the eleven arrows displayed in Figure~\ref{Fm-uniform-ext-quiver}.
\begin{figure}[ht]
\centering
\begin{tikzpicture}[
  x=1cm,
  y=1cm,
  every node/.style={font=\small},
  vertex/.style={circle,fill=black,inner sep=1.8pt},
  arr/.style={-{Latex[length=2mm]},thin},
  extra/.style={-{Latex[length=2mm]},thin,dashed,gray}
]
  \node[vertex] (v1) at (-2,-1.6) {};
  \node[below=2pt of v1] {$1$};
  \node[below left=12pt and 4pt of v1]
    {$\eta_1=0$};

  \node[vertex] (v2) at (-2,1.6) {};
  \node[above=2pt of v2] {$2$};
  \node[above left=12pt and 4pt of v2]
    {$\eta_2=u+v$};

  \node[vertex] (v3) at (2,-1.6) {};
  \node[below=2pt of v3] {$3$};
  \node[below right=12pt and 4pt of v3]
    {$\eta_3=u$};

  \node[vertex] (v4) at (2,1.6) {};
  \node[above=2pt of v4] {$4$};
  \node[above right=12pt and 4pt of v4]
    {$\eta_4=u-v$};


  \draw[arr] (v1) to[bend left=8] (v3);
  \draw[arr] (v3) to[bend left=8] (v1);

  \draw[arr] (v2) to[bend left=8] (v3);
  \draw[arr] (v3) to[bend left=8] (v2);

  \draw[arr] (v3) to[bend left=8] (v4);
  \draw[arr] (v4) to[bend left=8] (v3);

  \draw[arr] (v4) to[bend right=8] (v2);

  \draw[arr] (v4) -- (v1);


  \draw[extra] (v1) to[bend left=8] (v2);
  \draw[extra] (v2) to[bend left=8] (v1);

  \draw[extra] (v2) to[bend right=8] (v4);

  \draw[arr] (-0.9,-2.85) -- (-0.1,-2.85);
  \node[right=3pt] at (-0.1,-2.85)
    {present for every \(m\geq1\)};

  \draw[extra] (-0.9,-3.25) -- (-0.1,-3.25);
  \node[right=3pt,text=black] at (-0.1,-3.25)
    {additional for $m\geq2$};
\end{tikzpicture}

\caption{The full $\Ext_T^1$-quiver $Q_m$ on the shift set $S$. The solid arrows occur for every $m\geq1$, while the dashed arrows occur only for $m\geq2$.}
\label{Fm-uniform-ext-quiver}
\end{figure}
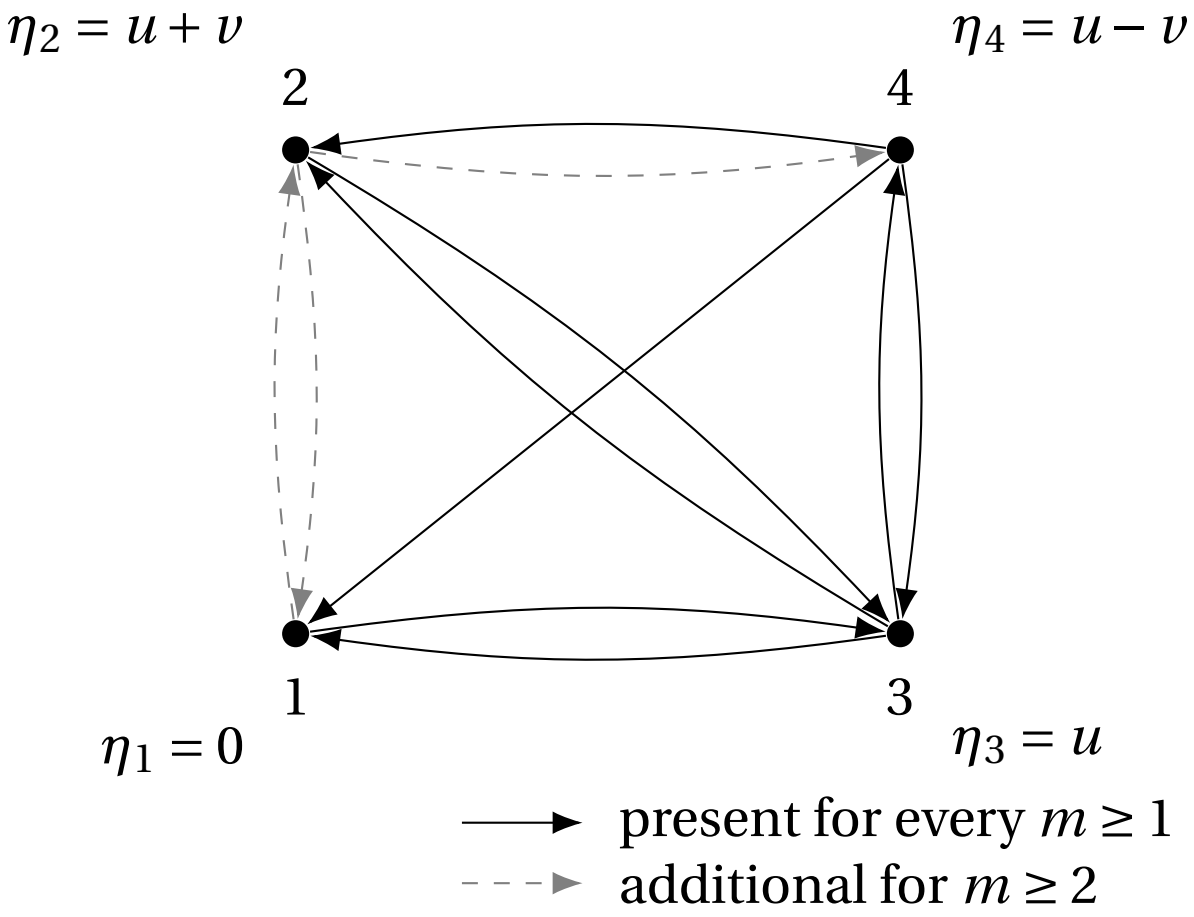
Indeed, all the corresponding source-minus-target character differences belong to $W_m$. For $m\geq2$, the only missing arrow between distinct vertices is $1\rightarrow4$, because $\eta_1-\eta_4=-u+v\notin W_m$. For $m=1$, one has
\[
W_1=\{u,u-v,v,-v,-2v,-u\}.
\]
The three characters $-u-v,~u+v,~2v$ do not belong to \(W_1\). Hence the arrows
\[
1\longrightarrow2,\qquad 2\longrightarrow1,\qquad 2\longrightarrow4
\]
are absent, leaving the eight solid arrows displayed in Figure~\ref{Fm-uniform-ext-quiver}.

Let $Q_m$ denote the full four-vertex Ext-quiver displayed in Figure~\ref{Fm-uniform-ext-quiver}. Assign the one-dimensional vector space $\CC$ to each vertex. Let $\Gamma\subset Q_m$ be the spanning tree consisting of
\[
3\longrightarrow1,\qquad 3\longrightarrow2,\qquad 4\longrightarrow1.
\]
Assign a nonzero scalar to each arrow of $\Gamma$, and assign the zero map to every arrow in $Q_m\setminus\Gamma$. Denote the resulting representation of $Q_m$ by $R_m$. The representation $R_m$ is Schur. Indeed, an endomorphism of $R_m$ is given by one scalar at each of the four vertices, and the
three nonzero maps on the connected spanning tree $\Gamma$ force these four scalars to be equal. Thus
\[
\End_{Q_m}(R_m)=\CC.
\]

Let $\Ff_m$ be the middle term of the equivariant extension
\begin{equation}\label{Fm-four-vertex-extension}
0\to \Gg_{m,1}\oplus\Gg_{m,2} \to \Ff_m \to \Gg_{m,3}\oplus\Gg_{m,4} \to 0,
\end{equation}
whose components corresponding to $3\rightarrow1,~3\rightarrow2,~4\rightarrow1$ are nonzero, while the component corresponding to $4\rightarrow2$ is zero. Consequently, \eqref{Fm-four-vertex-extension} corresponds precisely to $R_m$.

The extension category generated by $\{\Gg_{m,1},\ldots,\Gg_{m,4}\}$ is hereditary: these bundles are pairwise equivariantly orthogonal in degree zero, and
\[
\Ext_T^q(\Gg_{m,i},\Gg_{m,j})=0 \qquad \text{for all }q\geq2
\]
and all $i,j$. Therefore indecomposability of $R_m$ implies indecomposability of $\Ff_m$. Since $R_m$ is Schur, it is indecomposable, and hence $\Ff_m$ is an indecomposable toric $(a,b)$-aCM bundle. Moreover, we have 
\[
\mathrm{rank}(\Ff_m) = \sum_{i=1}^{4}\mathrm{rank}(\Gg_{m,i})=4(6m+1)= 24m+4.
\]
Let $\alpha=(1,1,1,1)$ be the dimension vector of $R_m$. The Euler form to be used here is the Euler form of the full quiver $Q_m$, including the arrows to which $R_m$ assigns the zero map. Hence
\[
q_{Q_m}(\alpha) =
\begin{cases}
4-8=-4,&m=1,\\
4-11=-7,&m\geq2.
\end{cases}
\]
Since $Q_m$ is hereditary and $\End_{Q_m}(R_m)=\CC$, the Euler-form identity gives
\[
\dim_\CC\Ext_{Q_m}^1(R_m,R_m)=\dim_\CC\End_{Q_m}(R_m)-q_{Q_m}(\alpha)=1-q_{Q_m}(\alpha).
\]
Therefore
\[
\dim_\CC\Ext_{Q_m}^1(R_m,R_m)=
\begin{cases}
5,&m=1,\\
8,&m\geq2.
\end{cases}
\]
Transporting this computation through the hereditary extension category gives
\[
\dim_\CC\Ext_T^1(\Ff_m,\Ff_m)=
\begin{cases}
5,&m=1,\\
8,&m\geq2,
\end{cases}
\qquad
\Ext_T^q(\Ff_m,\Ff_m)=0
\quad\text{for all }q\geq2.
\]
Set $\Ff:=\Ff_m$ with $c:=\dim_\CC\Ext_T^1(\Ff,\Ff)\geq 5$. Let $\Ww_{\Ff}$ be the full extension-closed subcategory generated by $\Ff$, namely the category of equivariant aCM bundles admitting a finite filtration whose successive factors are isomorphic to $\Ff$. Since
\[
\End_T(\Ff)=\CC, \qquad \Ext_T^q(\Ff,\Ff)=0 \quad(q\geq2),
\]
and $c\geq5$, there exists an exact representation embedding
\[
\mathbf{mod}\CC\langle x,y\rangle \to \Ww_{\Ff}
\]
by the same argument as in the proof of \cite[Theorem~5.3]{HH-Veronese}. Composing with the inclusion
\[
\Ww_{\Ff} \hookrightarrow \aCM_T\bigl(\FF_m,\Oo_{\FF_m}(a,b)\bigr)
\]
gives an exact functor that preserves indecomposable objects and reflects equivariant isomorphisms.

It remains to verify that polarization and character twists do not identify different objects in the image. Every object $\Ee\in\Ww_{\Ff}$ has a finite filtration whose successive factors are isomorphic to $\Ff$. If the filtration has length $r$, then $[\Ee]=r[\Ff]$ in $K_0(\FF_m)$. Consequently,
\[
\mathrm{rank}(\Ee)=r\cdot\mathrm{rank}(\Ff), \qquad c_1(\Ee)=r\cdot c_1(\Ff).
\]
Suppose that
\[
\Ee \cong_T \Ee'\otimes \Oo_{\FF_m}(t\!a,t\!b)\otimes\CC_\chi
\]
for two objects $\Ee,\Ee'\in\Ww_{\Ff}$. Comparing ranks shows that $\Ee$ and $\Ee'$ have the same filtration length. Therefore $c_1(\Ee)=c_1(\Ee')$. Comparison of determinants gives
\[
\Oo_{\FF_m}(t\!a,t\!b)^{\otimes\mathrm{rank}(\Ee')} \cong \Oo_{\FF_m}.
\]
Since $\Pic(\FF_m)$ is torsion-free and $\Oo_{\FF_m}(a,b)$ is nontrivial, it follows that $t=0$. Finally, a character twist translates the finite character support of the corresponding equivariant filtration data by $\chi$. A finite nonempty subset of the torsion-free character lattice cannot be invariant under a nonzero translation. Hence we obtain $\chi=0$. Thus the preceding representation embedding remains isomorphism-reflecting modulo polarization and character twists.
\end{proof}


\begin{theorem}\label{blow-up}
If $\bigl(\PP^2,\Oo_{\PP^2}(a+1)\bigr)$ is toric Ulrich-wild, then $\bigl(\FF_1,\Oo_{\FF_1}(a,a+1)\bigr)$ is also toric Ulrich-wild. 
\end{theorem}

\begin{proof}
Let $\pi: \FF_1 \rightarrow \PP^2$ be the blow-up at a point $p$. For a toric $(a+1)$-Ulrich bundle $\Uu$, define 
\[
\Theta(\Uu):=\pi^*\Uu \otimes \Oo_{\FF_1}(-1,0).
\]
We claim that $\Theta(\Uu)$ is $(a,a+1)$-Ulrich. First, we have
\[
\Theta(\Uu)\otimes \Oo_{\FF_1}(-a,-a-1) \cong \pi^*(\Uu(-a-1))
\]
so that $\mathrm{H}^\bullet (\Theta(\Uu)\otimes \Oo_{\FF_1}(-a,-a-1)) \cong \mathrm{H}^\bullet (\Uu(-a-1))=0$. Second, we have 
\[
\Theta(\Uu)\otimes \Oo_{\FF_1}(-2a,-2a-2) \cong \pi^*(\Uu(-2a-2))\otimes \Oo_{\FF_1}(1,0).
\]
Using the projection formula and Leray spectral sequence with 
\[
\pi_*\Oo_{\FF_1}(C)=\Oo_{\PP^2}, \qquad R^1\pi_*\Oo_{\FF_1}(C)\cong 0,
\]
one obtains 
\[
\mathrm{H}^\bullet( \Theta(\Uu)(-2a,-2a-2)) \cong \mathrm{H}^\bullet(\Uu(-2a-2))\cong 0.
\]
The cohomological criterion for Ulrich bundles on a surface now proves the claim. 

The operation $\Theta=\pi^*(-)\otimes\Oo_{\FF_1}(-1,0)$ is equivariant and exact. It is fully faithful, since the projection formula and the identity $\pi_*\Oo_{\FF_1}=\Oo_{\PP^2}$ give
\[
\Hom_{\FF_1}(\Theta(\Uu),\Theta(\Vv)) \cong\Hom_{\FF_1}(\pi^*\Uu,\pi^*\Vv)\cong\Hom_{\PP^2}(\Uu,\Vv).
\]
Consequently, $\Theta$ preserves indecomposability and reflects isomorphisms. Composing a representation embedding into $\Ulr_T(\PP^2, a+1)$ with $\Theta$ gives a representation embedding 
\[
\mathrm{mod}\CC\langle x,y\rangle \hookrightarrow \Ulr_T\bigl(\PP^2,\Oo_{\PP^2}(a+1)\bigr) \hookrightarrow \Ulr_T\bigl(\FF_1,\Oo_{\FF_1}(a,a+1)\bigr).
\]
It remains to check the equivalence relation used for toric representation type. If $r=\mathrm{rank}(\Uu)$, then we have
\[
c_1\!\left(\Theta(\Uu)\otimes \Oo_{\FF_1}(a,a+1)^{\otimes t}\right)
=\pi^*c_1(\Uu)+r\bigl((at-1)C+(a+1)tf\bigr),
\]
So two such images can be identified by a polarization twist only when $t=0$. Character twists are excluded after the same normalization of one filtration weight used in the Veronese representation embedding.
\end{proof}

\begin{corollary}\label{F1-a2-a3}
The polarized surface $\bigl(\FF_1,\Oo_{\FF_1}(a,a+1)\bigr)$ is toric Ulrich-wild for $a\in \{2,3\}$. In particular, both polarizations are toric-wild.
\end{corollary}

\begin{proof}
Applying Theorem \ref{blow-up} for $a=2,3$ and using \cite[Theorem 1.2]{HH-Veronese} proves the assertion.
\end{proof}

\begin{proposition}\label{F2-a=2,3}
The polarized toric surface
$\bigl(\FF_2,\Oo_{\FF_2}(a,2a+1)\bigr)$ is toric-wild for
$a\in\{2,3\}$.
\end{proposition}

\begin{proof}
We apply Proposition~\ref{one-sided-covering}. For $r\geq2$, let $\Kk_r$ be the toric syzygy bundle defined by
\begin{equation}\label{Ka-corrected}
0\to \Kk_r\to  V_r\otimes\Oo_{\FF_2}\to  \Oo_{\FF_2}(1,r)\to 0
\end{equation}
with $V_r:=\mathrm{H}^0\bigl(\Oo_{\FF_2}(1,r)\bigr)$. Then $\dim V_r=2r$, and, up to a common character translation,
\begin{equation}\label{Va-decomposition-corrected}
V_r\cong \left(\bigoplus_{j=0}^{r}\CC_{j\!v}\right) \oplus \left(\bigoplus_{j=0}^{r-2}\CC_{u+j\!v}\right).
\end{equation}
Set
\[
\Aa_a:=\Kk_{3a-4}\otimes\Oo_{\FF_2}(a-2,a-1), \qquad \Bb_a:=
\begin{cases}
\Kk_2^\vee\otimes\Oo_{\FF_2}(0,-1),&a=2;\\
\Kk_2\otimes\Oo_{\FF_2}(0,2),&a=3.
\end{cases}
\]
The cohomology sequence of \eqref{Ka-corrected}, the formula
\[
\pi_*\Oo_{\FF_2}(p,q)= \bigoplus_{i=0}^{p}\Oo_{\PP^1}(q-2i)\qquad \text{for } ~p\geq0,
\]
and Serre duality show that $\Aa_a$ and $\Bb_a$ are toric Schur $(a,2a+1)$-aCM bundles. The same evaluation sequences give
\begin{equation}\label{one-sided-Hom-F2}
\Hom_{\FF_2}(\Aa_a,\Bb_a)=0,
\end{equation}
whereas $\dim\Hom_{\FF_2}(\Bb_a,\Aa_a)=4$ for both $a=2$ and $a=3$. Thus the pair is not orthogonal, but \eqref{one-sided-Hom-F2} is exactly the hypothesis required in Proposition~\ref{one-sided-covering}. It remains to exhibit three distinct collinear characters in $\Ext^1_{\FF_2}(\Bb_a,\Aa_a)$.

\smallskip
\noindent\textbf{Case (a=2).}
Here we have
\[
\Aa_2=\Kk_2(0,1),\qquad \Bb_2=\Aa_2^\vee.
\]
In the equivariant Grothendieck group, \eqref{Ka-corrected} gives
\[
[\Aa_2]=[V_2\otimes\Oo_{\FF_2}(0,1)] -[\Oo_{\FF_2}(1,3)].
\]
Consequently,
\begin{equation}\label{A2-square-K-class}
[\Aa_2^{\otimes2}] =[V_2^{\otimes2}\otimes\Oo_{\FF_2}(0,2)] -2[V_2\otimes\Oo_{\FF_2}(1,4)] +[\Oo_{\FF_2}(2,6)].
\end{equation}
The multiplication map
\[
V_2\otimes \mathrm{H}^0\bigl(\Oo_{\FF_2}(0,1)\bigr) \to \mathrm{H}^0\bigl(\Oo_{\FF_2}(1,3)\bigr)
\]
is surjective. Its kernel has weights $v$ and $2v$; hence $\mathrm{H}^0(\Aa_2)$ has these two weights. The induced multiplication map $\mathrm{H}^0(\Aa_2)^{\otimes2}\rightarrow \mathrm{H}^0(\Aa_2^{\otimes2})$ is an isomorphism, so the latter space has weights
\[
2v,\qquad3v\ \text{ with multiplicity two},\qquad4v.
\]
Taking the equivariant Euler characteristic in \eqref{A2-square-K-class} and subtracting these four global sections gives
\begin{equation}\label{A2-reverse-Ext-weights}
\mathrm{H}^1(\Aa_2^{\otimes2}) \cong\bigoplus_{j=0}^{4}\CC_{u+j\!v}, \qquad \mathrm{H}^2(\Aa_2^{\otimes2})=0,
\end{equation}
up to a common character translation. Since $\Ext^1(\Bb_2,\Aa_2) \cong \mathrm{H}^1(\Aa_2^{\otimes2})$, this extension group contains five consecutive, and in particular three distinct collinear, characters.

\smallskip
\noindent\textbf{Case (a=3).}
Here we have
\[
\Aa_3=\Kk_5(1,2),\qquad \Bb_3=\Kk_2(0,2).
\]
Applying $\Hom_{\FF_2}(\Bb_3,-)$ to
\[
0\to \Aa_3\to V_5\otimes\Oo_{\FF_2}(1,2) \to \Oo_{\FF_2}(2,7)\to 0
\]
gives, in particular, a surjection
\begin{equation}\label{a3-reverse-surjection}
\Ext^1_{\FF_2}(\Bb_3,\Aa_3) \to V_5\otimes \Ext^1_{\FF_2}\bigl(\Bb_3,\Oo_{\FF_2}(1,2)\bigr) \to 0,
\end{equation}
because
$\Ext^1_{\FF_2}(\Bb_3,\Oo_{\FF_2}(2,7))=0$. The dual of \eqref{Ka-corrected} for $r=2$, twisted by $\Oo_{\FF_2}(1,0)$, is
\[
0\to \Oo_{\FF_2}(0,-2) \to V_2^\vee\otimes\Oo_{\FF_2}(1,0) \to \Kk_2^\vee(1,0) \to 0.
\]
Since $\Kk_2^\vee(1,0) =\Bb_3^\vee\otimes\Oo_{\FF_2}(1,2)$, its first cohomology is $\Ext^1_{\FF_2}\bigl(\Bb_3,\Oo_{\FF_2}(1,2)\bigr)$. Now $\mathrm{H}^1(\Oo_{\FF_2}(1,0))$ is one-dimensional. With compatible linearizations, the four weights of $V_2^\vee\otimes \mathrm{H}^1(\Oo_{\FF_2}(1,0))$ are
\[
-v,\qquad u-v,\qquad u-2v,\qquad u-3v,
\]
up to a common translation. The map from $\mathrm{H}^1(\Oo_{\FF_2}(0,-2))$ is nonzero and its image is the $(-v)$-weight space. Therefore
\begin{equation}\label{a3-three-reverse-weights}
\Ext^1_{\FF_2}\bigl(\Bb_3,\Oo_{\FF_2}(1,2)\bigr)\cong \CC_{u-v}\oplus\CC_{u-2v}\oplus\CC_{u-3v},
\end{equation}
again up to a common translation. Choose any weight $\lambda$ of $V_5$. By the surjection \eqref{a3-reverse-surjection}, the three consecutive weights
\[
\lambda+u-v,\qquad \lambda+u-2v,\qquad \lambda+u-3v
\]
occur in $\Ext^1_{\FF_2}(\Bb_3,\Aa_3)$.

Thus, in both cases, the extension-weight covering quiver for the ordered pair $(\Aa_a,\Bb_a)$ contains the rank-one three-arrow skeleton used in Claim~\ref{three-cycles}. It consequently contains finite connected full patches $\Gamma$ with
\[
q_\Gamma(\mathbf1)=\#\Gamma_0-\#\Gamma_1\leq-2.
\]
Such a patch is a wild hereditary quiver. Proposition \ref{one-sided-covering} sends its indecomposable representations to indecomposable toric aCM bundles and reflects isomorphisms. Composing with a representation embedding
\[
\mathbf{mod}\CC\langle x,y\rangle\to \Rep(\Gamma)
\]
therefore proves toric wildness.

Finally, comparison of first Chern classes excludes a nonzero polarization twist. A character twist translates the finite support of the covering-quiver representation; after one support vertex has been normalized, a finite nonempty subset of the torsion-free lattice $M$ cannot be invariant under a nonzero translation. Hence the construction also reflects isomorphisms modulo polarization and character twists.
\end{proof}


\section{Higher-dimensional scrolls}\label{higher}
In this section $S=S(e_0,\ldots,e_n)$ has dimension $n+1\geq3$, and $\Ll=\Oo_S(a,d)$ is an arbitrary ample polarization. We prove Theorem~\ref{intro-main} for higher dimensional case.

\begin{lemma}\label{AB-acm}
The two line bundles 
\begin{equation}\label{AB-main}
\Aa_{\mathrm u}:=\Oo_S(a-1,-1),\qquad \Bb_{\mathrm u}:=\Oo_S(a-2,\delta_n+1)
\end{equation}
are $\Ll$-aCM for any $\Ll=\Oo_S(a,d)$.
\end{lemma}

\begin{proof}
Note that $\Aa_{\mathrm u}\!\otimes\! \Ll^{\otimes t} \cong \Oo_S\left(p_1(t), q_1(t)\right)$ with $p_1(t)=(t+1)a-1$ and $q_1(t)=td-1$. If $t\geq0$, then $p_1(t)\geq0$ and $q_1(t)\geq-1$. Every summand of
\[
\mathrm{Sym}^{p_1(t)}(\Ee_0)\otimes\Oo_{\PP^1}(q_1(t))
\]
has degree at least $q_1(t)\geq-1$, because every $\delta_i$ is nonnegative. It therefore has no $\mathrm{H}^1(-)$ on $\PP^1$. If $t=-1$, then $p_1(-1)=-1$, which lies in the relatively acyclic range. If $t\leq-2$, either $-n\leq p_1(t)\leq-1$, in which case all cohomology vanishes, or $p_1(t)\leq-n-1$. In the latter case, Lemma~\ref{direct-images} gives
\[
R^n\pi_*\left(\Aa_{\mathrm u}\otimes \Ll^{\otimes t}\right) \cong \mathrm{Sym}^{-p_1(t)-n-1}(\Ee_0^\vee) \otimes\Oo_{\PP^1}(q_1(t)-c_0).
\]
All its summands have degree at most $q_1(t)-c_0<0$, so it has no global sections. Hence $\mathrm{H}^n(\Aa_{\mathrm u}\otimes \Ll^{\otimes t})=0$. This proves that $\Aa_{\mathrm u}$ is $\Ll$-aCM.

For $\Bb_{\mathrm u}$, one has $ \Bb_{\mathrm u}\otimes \Ll^{\otimes t}\cong \Oo_S\bigl(p_2(t), q_2(t)\bigr)$ with $p_2(t)=(t+1)a-2$ and $q_2(t)=td+\delta_n+1$. Suppose first that $t\geq0$. If $a\geq2$, we have $p_2(t)\ge 0$. If $a=1$ and $t=0$, it equals $-1$ and the bundle is relatively acyclic; if $a=1$ and $t\geq1$, it is again nonnegative. Whenever it is nonnegative, every summand of the direct image has degree at least $q_2(t)\geq1$, and hence has no $\mathrm{H}^1(-)$. Now write $t=-m$ with $m\geq1$. For $m=1$, we have $p_2(-1)=-2$. Since $n\geq2$, this lies in the relatively acyclic range. More generally, the only case requiring attention is $(1-m)a-2\leq-n-1$, because otherwise $p_2(t)$ remains in the relatively acyclic range. The inequality is equivalent to $(m-1)a\geq n-1$, and therefore implies $m\geq2$. By Lemma~\ref{direct-images}, every summand of $R^n\pi_*\Bb_{\mathrm u}\otimes \Oo_S(-ma,-md)$ has degree at most
\[
-md+\delta_n+1-c_0 \leq -2+\delta_n+1-c_0=\delta_n-c_0-1\leq-1.
\]
It follows that $\mathrm{H}^0(R^n\pi_*\Bb_{\mathrm u}\otimes \Oo_S(-ma,-md))=0$, and hence $\mathrm{H}^n(\Bb_{\mathrm u}\otimes \Oo_S(-ma,-md))=0$.  This proves that $\Bb_{\mathrm u}$ is $\Ll$-aCM.
\end{proof}

\begin{proposition}\label{uniform-orth-ext}
The pair $(\Aa_{\mathrm u}, \Bb_{\mathrm u})$ in Lemma \ref{AB-acm} is orthogonal, i.e. 
\[
\Hom_S(\Aa_{\mathrm u},\Bb_{\mathrm u})\cong \Hom_S(\Bb_{\mathrm u},\Aa_{\mathrm u})\cong 0.
\]
\end{proposition}

\begin{proof}
We have $\Hom_S(\Aa_{\mathrm u},\Bb_{\mathrm u})\cong \mathrm{H}^0(\Oo_S(-1,\delta_n+2))=0$, because the restriction to every fibre is $\Oo_{\PP^n}(-1)$. For the reverse $\Hom$-vanishing, the projection formula gives
\[
\Hom_S(\Bb_{\mathrm u},\Aa_{\mathrm u})\cong \mathrm{H}^0(\Oo_S(1,-\delta_n-2))\cong \bigoplus_{i=0}^{n} \mathrm{H}^0\bigl(\Oo_{\PP^1}(\delta_i-\delta_n-2)\bigr).
\]
Since $\delta_i-\delta_n-2\leq-2$, all these summands have no global sections.
\end{proof}

Since $\Aa_{\mathrm u}$ and $\Bb_{\mathrm u}$ are line bundles, they are simple. Lemma~\ref{AB-acm} and Proposition~\ref{uniform-orth-ext} therefore show that the pair $(\Aa_{\mathrm u},\Bb_{\mathrm u})$ satisfies all the hypotheses of Theorem~\ref{general-covering}. 

Now we have
\begin{equation}\label{ext_uniform}
\Ext^1_S(\Bb_{\mathrm u},\Aa_{\mathrm u})\cong \mathrm{H}^1(\Oo_S(1,-\delta_n-2))\cong \bigoplus_{i=0}^{n} \mathrm{H}^1\bigl(\Oo_{\PP^1}(\delta_i-\delta_n-2)\bigr).
\end{equation}
Consequently, we obtain
\begin{equation}\label{P}
\mathrm{P}=\mathrm{P}(a,d,\boldsymbol\delta):=\dim_{\CC}\Ext_S^1(\Bb_{\mathrm u},\Aa_{\mathrm u})=\sum_{i=0}^{n}(\delta_n+1-\delta_i)\geq n+1\geq3,
\end{equation}
because $\delta_n+1-\delta_i \ge 1$ for each $i$. 

We now describe the torus-character decomposition of \eqref{ext_uniform} explicitly. Let $T_{\mathrm b}\cong \CC^\times$ be the dense torus of the base $\PP^1$. Choose homogeneous coordinates $[x_0:x_1]$ on $\PP^1$ and let $\lambda\cdot[x_0:x_1]=[x_0:\lambda x_1]$. Let $\epsilon\in S^*(T_{\mathrm b}) :=\Hom(T_{\mathrm b},\mathbb{G}_m)$ denote the standard character, defined by $\epsilon(\lambda)=\lambda$. Thus $S^*(T_{\mathrm b})=\ZZ\epsilon$. On the chart $U_0=\{x_0\neq0\}$, with coordinate $z=x_1/x_0$, we have $\lambda\cdot z=\lambda z$ with $\mathrm{wt}(z)=\epsilon$.

Let $\widetilde T_{\mathrm f}=(\CC^\times)^{n+1}$ act diagonally on the summands of $\Ee_0=\bigoplus_{i=0}^{n}\Oo_{\PP^1}(\delta_i)$, and denote its standard characters by $\eta_0,\ldots,\eta_n$. The diagonal subgroup acts by a common scalar and acts trivially on the projective fibres, so the effective fibre torus is
\[
T_{\mathrm f}=\widetilde T_{\mathrm f}~/~\CC^\times_{\mathrm{diag}} \cong (\CC^\times)^n.
\]
Its character lattice can be identified with
\[
S^*(T_{\mathrm f}) =\left \{(m_0,\ldots,m_n)\in\ZZ^{n+1}\;\middle|\;\sum_{i=0}^{n}m_i=0\right\}
\]
with basis $\left\{ \bar\eta_1, \dots, \bar\eta_n\right\}$ with $\bar\eta_i:=\eta_i-\eta_0$. The dense torus of $S$ is an extension of $T_{\mathrm b}$ by $T_{\mathrm f}$. After choosing the standard splitting on the dense base torus, we may write $T=T_{\mathrm b}\times T_{\mathrm f}$ so that 
\begin{equation}
M:=S^*(T)=\ZZ\epsilon\oplus \bigoplus_{i=1}^{n}\ZZ\bar\eta_i.
\end{equation}

\noindent For a multi-index
\[
J=(j_0,\ldots,j_n)\in\ZZ_{\geq0}^{n+1} \qquad \text{with }~~ |J|:=j_0+\cdots+j_n=1,
\]
let $y^J=y_0^{j_0}\cdots y_n^{j_n}$ denote the corresponding basis monomial in $\mathrm{Sym}^1(\Ee_0)=\Ee_0$, and put
\[
\delta(J):=J\cdot\boldsymbol\delta=\sum_{i=0}^{n}j_i\delta_i.
\]
Relative to the reference vector $y_0$, the fibre character of $y^J$ is
\begin{equation}\label{fibre-J}
\rho_J:=\sum_{i=0}^{n}j_i\eta_i-\eta_0=\sum_{i=1}^{n}j_i\bar\eta_i \in S^*(T_{\mathrm f}).
\end{equation}
In particular, the map $J\mapsto\rho_J$ is injective: the coefficient of $\bar\eta_i$ recovers $j_i$ for $i\geq1$, and then $j_0=1-\sum_{i=1}^{n}j_i$.
For the multi-index having $j_i=1$, write $\rho_i:=\rho_J$.

For each $i$, let $J_i$ be the multi-index with $j_i=1$ and all other entries zero. The corresponding summand of \eqref{ext_uniform} is $\mathrm{H}^1(\Oo_{\PP^1}(\delta_i-\delta_n-2))$, and it is nonzero precisely when $\delta_n-\delta_i+2\geq2$: in that case it has dimension $\delta_n+1-\delta_i$. Consider the open cover $\{U_0, U_1\}$ of $\PP^1$ with $U_i:=\{x_i \neq 0\}$. Using the standard linearization and the $U_0$-trivialization of $\Oo_{\PP^1}(\delta_i-\delta_n-2)$, its first cohomology has the \v{C}ech basis
\begin{equation}\label{cech-basis}
\xi_{i,m}:=\left[z^{-m}\right], \qquad 1\leq m\leq \delta_n-\delta_i+1.
\end{equation}
Indeed, Laurent monomials $z^n$ with $n\geq0$ extend over $U_0$, while those with $n\leq \delta_i-\delta_n-2$ extend, after applying the transition function, over $U_1$. The remaining classes are exactly $z^{-1},\ldots,z^{\delta_i-1-\delta_n}$. Since $\mathrm{wt}(z)=\epsilon$, these classes have base weights $\mathrm{wt}(\xi_{i,m})=-m\epsilon$, up to the common character determined by the chosen linearization of the $J$-summand. Equivalently, by Serre duality they are dual to the monomial basis
\[
x_0^{\delta_n-\delta_i-\ell}x_1^\ell, \qquad 0\leq\ell\leq \delta_n-\delta_i,
\]
of $\mathrm{H}^0(\Oo_{\PP^1}(\delta_n-\delta_i))$. Combining this with \eqref{fibre-J}, we obtain a basis
\begin{equation}\label{index-set-ext-weights}
\left\{ e_{i,m}:=y_i\otimes\xi_{i,m}\;\middle|\;0\leq i\leq n,\ 1\leq m\leq \delta_n-\delta_i+1\right\}
\end{equation}
for the extension space \eqref{ext_uniform}. After fixing the linearizations once and for all, its total character has the form
\begin{equation}\label{total-weight}
\Lambda:=\left\{ \mu_{i,m}=\rho_i-m\epsilon+\mu_0 \;\middle|\;0\leq i\leq n,\ 1\leq m\leq \delta_n-\delta_i+1\right\}.
\end{equation}
Here, $\mu_0\in M=S^*(T)$ is one common translation coming from the linearizations of $\Aa_{\mathrm u}$ and $\Bb_{\mathrm u}$. 

\begin{proposition}\label{multiplicity-free}
The $T$-representation $\Ext_S^1(\Bb_{\mathrm u},\Aa_{\mathrm u})$ is multiplicity-free. More precisely, the vectors $e_{i,m}$ indexed by \eqref{index-set-ext-weights} are weight vectors, and
\[
\mu_{i,m}=\mu_{i',m'}\quad\Longrightarrow\quad i=i'\text{ and }m=m'.
\]
Consequently,
\[
\Ext_S^1(\Bb_{\mathrm u},\Aa_{\mathrm u})=\bigoplus_{\chi\in \Lambda}\CC_{\chi}=\bigoplus_{\substack{0\le i \le n \\ 1\leq m\leq \delta_n-\delta_i+1}} \CC_{\mu_{i,m}},
\]
and every nonzero character space is one-dimensional.
\end{proposition}

\begin{proof}
Suppose $\mu_{i,m}=\mu_{i',m'}$. Project this equality from $S^*(T)=S^*(T_{\mathrm b})\oplus S^*(T_{\mathrm f})$ to the fibre-character lattice. Formula \eqref{total-weight} gives $\rho_{J_i}=\rho_{J_{i'}}$, where $J_i$ and $J_{i'}$ are the multi-indices corresponding to $i$ and $i'$. The injectivity following \eqref{fibre-J} implies $i=i'$. Projecting the original equality to the base-character lattice now gives $-m\epsilon=-m'\epsilon$, so $m=m'$. Thus no two distinct basis vectors have the same total character. Finally, for a fixed $i$ the number of allowed values of $m$ is $\delta_n-\delta_i+1$ when the summand is nonzero. Summing over the indices $i$ recovers exactly the dimension in \eqref{P}.
\end{proof}

The equivariant extension classes satisfy
\begin{equation}\label{scroll-equiv-ext}
\Ext_T^1((\Bb_{\mathrm u})_\psi,(\Aa_{\mathrm u})_\chi)\cong \Ext_S^1(\Bb_{\mathrm u},\Aa_{\mathrm u})_{\psi-\chi},
\end{equation}
which is thus one-dimensional precisely when $\psi-\chi\in\Lambda$, and is zero otherwise by Proposition \ref{multiplicity-free}. 

Let $\widetilde K_\Lambda:=\widetilde K(\Aa_{\mathrm u},\Bb_{\mathrm u})$ be the extension-weight covering quiver of the pair $(\Aa_{\mathrm u},\Bb_{\mathrm u})$. By Proposition~\ref{multiplicity-free}, its vertices are
\[
Q_0=\left\{A_\chi~\mid~\chi\in M\right\} ~\amalg ~\left\{B_\psi~\mid~\psi\in M\right \}
\]
and it has one arrow $B_\psi\rightarrow A_\chi$ precisely when $\psi-\chi\in\Lambda$. By Theorem~\ref{general-covering}, restriction to any finite subquiver $\Gamma\subset\widetilde K_\Lambda$ gives an exact fully faithful functor
\[
\Phi_{\Aa_{\mathrm u},\Bb_{\mathrm u}}|_{\Rep(\Gamma)}:
\Rep(\Gamma)\longrightarrow\aCM_T(S,\Ll).
\]
In particular, it preserves indecomposable and Schur objects, reflects isomorphisms, and induces injective maps on first extension groups.

\begin{proposition}\label{main-criterion}
The polarized variety $\bigl( S, \Oo_S(a,d)\bigr)$ is toric-wild for $n\ge 2$. 
\end{proposition}

\begin{proof}
By \eqref{P} and Proposition~\ref{multiplicity-free}, $\Lambda$ contains at least three distinct characters. Proposition~\ref{existence-finite-quiver} therefore supplies a finite connected subquiver $\Gamma$ for which
\[
\#\Gamma_1-\#\Gamma_0\geq2.
\]
Every arrow of $\Gamma$ goes from a $B$-vertex to an $A$-vertex, so $\Gamma$ is acyclic and therefore hereditary. For $\alpha=(1,\ldots,1)$, choose a
representation $R$ for which every arrow map is nonzero. Connectivity gives $\End_\Gamma(R)=\CC$, and the Euler-form identity gives
\[
\dim_\CC\Ext^1_\Gamma(R,R)=1-q_\Gamma(\alpha)=1+\#\Gamma_1-\#\Gamma_0 \geq3.
\]
Choose three independent elements of $\Ext^1_\Gamma(R,R)$. The standard universal self-extension construction \cite[Theorem~5.3]{HH-Veronese} gives an exact representation embedding
\[
\Psi: \mathbf{mod}\CC\langle x,y\rangle \longrightarrow \Filt_\Gamma(R)
\subset\Rep(\Gamma).
\]
Let $V=(W;X,Y)$ be a finite-dimensional $\CC\langle x,y\rangle$-module and set $r:=\dim_\CC W$. The standard construction realizes $\Psi(V)$ as the middle term of the self-extension
\[
0\to R\otimes_\CC W \to \Psi(V) \to R\otimes_\CC W \to 0,
\]
whose extension class is
\[
\xi_0\otimes I_W+\xi_x\otimes X+\xi_y\otimes Y.
\]
Since $R\otimes_\CC W\cong R^{\oplus r}$, the representation $\Psi(V)$ has a filtration with $2r$ successive factors isomorphic to $R$. Consequently, we obtain
\begin{equation}\label{scroll-controlled-dimension-vector}
\dim\Psi(V)=2r\alpha.
\end{equation}
Therefore the composite
\[
\Phi_{\Aa_{\mathrm u},\Bb_{\mathrm u}}\circ\Psi:
\mathbf{mod}\CC\langle x,y\rangle
\longrightarrow \aCM_T\bigl(S,\Oo_S(a,d)\bigr)
\]
is exact, preserves indecomposable objects, and reflects equivariant isomorphisms.

It remains to consider polarization and character twists. Suppose
\[
\Ee_{\Psi(M)} \cong_T \Ee_{\Psi(N)}\otimes \Oo_S(q\!a,q\!d)\otimes\CC_\chi.
\]
Comparing ranks and using \eqref{scroll-controlled-dimension-vector}, we obtain $\dim M=\dim N$. Thus $\Psi(M)$ and $\Psi(N)$ have the same dimension vector, so the corresponding untwisted middle terms have the same first Chern class. Comparing determinants gives
\[
\Oo_S(q\!a,q\!d)^{\otimes\mathrm{rank}\Ee_{\Psi(N)}}\cong\Oo_S.
\]
Since $\Pic(S)$ is torsion-free and $\Oo_S(a,d)$ is nontrivial, $q=0$. Moreover, every nonzero object in $\Filt_\Gamma(R)$ has the fixed finite support $\Gamma_0$. A character twist translates this support; hence $\Gamma_0+\chi=\Gamma_0$. A finite nonempty subset of the torsion-free lattice $M$ cannot be invariant under a nonzero translation, so $\chi=0$. Full faithfulness of $\Phi_{\Aa_{\mathrm u},\Bb_{\mathrm u}}$, followed by the isomorphism-reflecting property of $\Psi$, gives $M\cong N$.
\end{proof}


\end{document}